\documentclass[12pt]{amsart}
\usepackage[mathscr]{euscript}
\usepackage{amsmath}
\usepackage{amsmath,amsfonts,amssymb,amsthm}
\usepackage{graphicx,color}
\DeclareMathRadical{\sqrtsign}{symbols}{"70}{largesymbols}{"70}
\providecommand{\abs}[1]{\lvert#1\rvert}

\newlength{\figboxwidth}             
\newcommand{\infinity}{\infty}

\def\@ifundefined#1#2#3%
  {\expandafter\ifx\csname#1\endcsname\relax#2\else#3\fi}

\@ifundefined{theoremstyle}{
}{
\theoremstyle{plain} 
}
\newtheorem{theorem}{Theorem}[section]

\newtheorem{proposition}[theorem]{Proposition}
\newtheorem{lemma}[theorem]{Lemma}

\newtheorem{corollary}[theorem]{Corollary}

\@ifundefined{theoremstyle}{
}{
\theoremstyle{definition} 
}
\newtheorem{definition}[theorem]{Definition}

\newtheorem{remark}[theorem]{Remark}

\mathchardef\GG="321D
\newcommand{\mcc}[1]{{}}

\numberwithin{equation}{section}

\title[General properties of the Markov and Lagrange dynamical spectra]
{General properties of the Markov and Lagrange dynamical spectra}

\author{Carlos Gustavo Moreira}   

\address{Carlos G. Moreira: 
IMPA, Instituto de Matem\'atica Pura e Aplicada, Rio de Janeiro, 22460320, Brazil.
}
\email{gugu@impa.br}

\author{Christian Camilo Silva Villamil}  

\address{Christian Camilo Silva Villamil: 
 Shenzhen International Center for Mathematics, Southern University of Science and Technology, Shenzhen, 518000, China.}
\email{ccsilvav@sustech.edu.cn}

\author{Raúl Ures}
\address{Raúl Ures: Department of Mathematics and Shenzhen International Center for Mathematics, Southern University of Science and Technology, Shenzhen, 518000, China.}
\email{ures@sustech.edu.cn}


\begin{document}

\begin{abstract}

The dynamical Markov and Lagrange spectra are widely studied subsets of the real line that share some similarities with the classical spectra. A classical theorem of E. Gbur states that if the Markov value of a sequence is attained at least three times, then the sequence must be periodic. Moreover, the theorem shows that the number three is optimal. In this paper, we study extensions of this theorem to the dynamical setting. We also prove that every non-empty compact subset of the real line is the Lagrange spectrum associated with some continuous function and some surface diffeomorphism with a horseshoe.
\end{abstract}

\maketitle

\tableofcontents

\section{Introduction}\label{s.introduction}

The classical Lagrange and Markov spectra are closed subsets of the real line related to Diophantine approximation. They arise naturally in the study of rational approximations of irrational numbers and of indefinite binary quadratic forms, respectively. 

It is worth pointing out here that the Lagrange and Markov spectra can be defined in the following \emph{dynamical} way in terms of the continued fraction algorithm: denote by $[a_0,a_1,\dots]$ the continued fraction $a_0+\frac{1}{a_1+\frac{1}{\ddots}}$. Let $\Sigma=\mathbb{N}^{\mathbb{Z}}$ be the space of bi-infinite sequences of positive integers, $\sigma:\Sigma\to\Sigma$ be the left-shift map given by  $\sigma((a_k)_{k\in\mathbb{Z}}) = (a_{k+1})_{k\in\mathbb{Z}}$, and let $f_0:\Sigma\to\mathbb{R}$ be the function
$$f_0((a_k)_{k\in\mathbb{Z}}) = [a_0, a_1,\dots] + [0; a_{-1}, a_{-2},\dots].$$
Then
$$\mathcal{L}=\left\{\limsup_{n\to\infty}f_0(\sigma^n(\theta))<\infty:\theta\in\Sigma\right\} \quad \textrm{and} \quad \mathcal{M}= \left\{\sup_{n\in\mathbb{Z}}f_0(\sigma^n(\theta))<\infty:\theta\in\Sigma\right\}.$$

The reader can find more information about the structure of these sets in the classical book \cite{CF} of Cusick and Flahive, but let us mention here that:
\begin{itemize}
\item Markov showed that $\mathcal{L}\cap(-\infty, 3)=\mathcal{M}\cap(-\infty, 3)=\{\sqrt{9-4/z_n^2}:n\in \mathbb{N}\}$ where $z_n$ are the \emph{Markov numbers}, that is, the largest coordinate of a triple $(x_n,y_n,z_n)\in \mathbb{N}^3$ satisfying the Markov equation 
$$x_n^2+y_n^2+z_n^2=3x_ny_nz_n.$$
\item Hall showed that $\mathcal{L}$ ($\subset\mathcal{M}$) contains a half-line and Freiman determined the largest half-line contained in the spectra, namely $[c,+\infty)$ where 
$$c=\frac{2221564096+283748\sqrt{462}}{491993569}\simeq 4.52782956\dots$$
\item E. Gbur showed in \cite{Gbur} that if for some $(a_n)_{n\in\mathbb{Z}}\in \Sigma$ there are $k_1,k_2,k_3\in \mathbb{Z}$ pairwise distinct and such that 
$$f_0(\sigma^{k_1}((a_k)_{k\in\mathbb{Z}}))=f_0(\sigma^{k_2}((a_k)_{k\in\mathbb{Z}}))=f_0(\sigma^{k_3}((a_k)_{k\in\mathbb{Z}})),$$
then $(a_k)_{k\in\mathbb{Z}}$ is a periodic sequence and $$\sup_{n\in\mathbb{Z}}f_0(\sigma^n((a_k)_{k\in\mathbb{Z}}))=\limsup_{n\to\infty}f_0(\sigma^n((a_k)_{k\in\mathbb{Z}}))\in \mathcal{L}.$$
Moreover, the number $3$ is optimal because the sequence $\eta\in \Sigma$ given by
$$(\overline{2,1,2,2,1,1,2,2,2};2,1,2,2,1,1,2,2,2,2,1,2,2,1,1,2,2,1,1\overline{,2,2,1,1,2,2,1,2,2})$$
is such that $\sup_{n\in\mathbb{Z}}f_0(\sigma^n(\eta))\notin \mathcal{L}$ and $\sup_{n\in\mathbb{Z}}f_0(\sigma^n(\eta))$ is attained at exactly two different positions of $\eta$.
\item Moreira proved in \cite{M3} several results on the geometry of the Markov and Lagrange spectra, for example, that the map $d:\mathbb{R} \rightarrow [0,1]$, given by
$$d(t)=HD(\mathcal{L}\cap(-\infty,t))= HD(\mathcal{M}\cap(-\infty,t)),$$
(where $HD(X)$ denotes the Hausdorff dimension of the set $X$) is continuous, surjective and such that $\max\{t\in\mathbb{R}:d(t)=0\}=3.$
\end{itemize}

In the sequel, we will consider the natural generalization of the classical Lagrange and Markov spectra in the context of smooth diffeomorphisms of compact Riemannian manifolds: let $\varphi:S\rightarrow S$ be a $C^{\infty}$-diffeomorphism of a compact Riemannian manifold $S$ and let $f:S\rightarrow \mathbb{R}$ be a continuous function. Following the above characterization of the classical spectra, we define the maps $\ell_{\varphi,f}: S \rightarrow \mathbb{R}$ and $m_{\varphi,f}: S \rightarrow \mathbb{R}$ given by $\ell_{\varphi,f}(x)=\limsup_{n\to \infty}f(\varphi^n(x))$ and $m_{\varphi,f}(x)=\sup_{n\in\mathbb{Z}}f(\varphi^n(x))$ for $x\in S$ and call $\ell_{\varphi,f}(x)$ the \textit{Lagrange value} of $x$ associated with $f$ and $\varphi$ and also $m_{\varphi,f}(x)$ the \textit{Markov value} of $x$ associated with $f$ and $\varphi$. Given $X\subset S$, closed and $\varphi$-invariant, the sets 
$$\mathcal{L}_{X,\varphi,f}=\ell_{\varphi,f}(X)=\{\ell_{\varphi,f}(x):x\in X\}$$
and
$$\mathcal{M}_{X,\varphi,f}=m_{\varphi,f}(X)=\{m_{\varphi,f}(x):x\in X\}$$
are called, respectively, the \textit{Lagrange spectrum} of $(X,\varphi,f)$ and the \textit{Markov spectrum} of $(X,\varphi,\\ f)$. As in the classical case, it is easy to verify that $\mathcal{L}_{X,\varphi,f}\subset \mathcal{M}_{X,\varphi,f}$. In this article, we will mainly consider the cases when $X=S$ or $X=\Lambda$ is a horseshoe\footnote{i.e., a non-empty compact invariant hyperbolic set of saddle type which is transitive, locally maximal, and not reduced to a periodic orbit (cf. \cite{PT93} for more details).} for $\varphi$. 

It turns out that dynamical Markov and Lagrange spectra associated with hyperbolic dynamics are closely related to the classical Markov and Lagrange spectra. Several results on the Markov and Lagrange dynamical spectra associated with horseshoes in dimension 2, which are analogous to previously known results on the classical spectra, were obtained recently: in \cite{MR2} it is shown that typical dynamical spectra associated with horseshoes with Hausdorff dimensions larger than one have non-empty interior (as do the classical ones). In \cite{M4} it is shown that typical Markov and Lagrange dynamical spectra associated with horseshoes have the same minimum, which is an isolated point in both spectra and is the image under the function of a periodic point of the horseshoe. 

Moreira's theorem in \cite{M3} was first generalized in \cite{CMM16} in the context of {\it conservative} diffeomorphisms with a horseshoe with Hausdorff dimension smaller than $1$, and later the condition on the dimension of the horseshoe was removed in \cite{GCD}. More specifically, the authors proved that for typical choices of the dynamics and of the real function, the intersections of the corresponding dynamical Markov and Lagrange spectra with half-lines $(-\infty,t)$ have the same Hausdorff dimension, and this defines a continuous function of $t$.

Here we do something similar and try to generalize Gbur's result to the dynamical setting. Inspired by it, let us give the following definition:

\begin{definition}
Let $\varphi:S\rightarrow S$ be a $C^{\infinity}$-diffeomorphism of a compact Riemannian manifold $S$, $f:S\rightarrow \mathbb{R}$ be a differentiable function and $X\subset S$, closed and $\varphi$-invariant. Given $m\in \mathbb{N}$, we say that the triple $(X,\varphi,f)$ satisfies the property $G(m)$ if, whenever we can find $k_1,\dots, k_m\in \mathbb{Z}$ pairwise distinct and $x\in X$ such that 
$$f(\varphi^{k_1}(x))=\dots=f(\varphi^{k_m}(x)),$$ 
then $x\in \textit{Per}(\varphi)$. Analogously, we say that $(X,\varphi,f)$ satisfies the property $G^*(m)$, where $m\geq 2$, if it satisfies $G(m)$ but does not satisfy $G(m-1)$. 
\end{definition}

The following properties follow from the definition:
\begin{itemize}
    \item If $(X,\varphi,f)$ satisfies $G(m)$, then it satisfies $G(k)$ for $k\geq m$.
    \item $(X,\varphi,f)$ does not satisfy $G(1)$, unless $X\subset \textit{Per}(\varphi)$. Thus, if $X\nsubseteq \textit{Per}(\varphi)$, then $(X,\varphi,f)$ satisfies $G^*(2)$ if and only if it satisfies $G(2)$. 
    \item If $(X,\varphi,f)$ satisfies $G(m)$ and for some $x\in X$ we can find $k_1,\dots, k_m\in \mathbb{Z}$ pairwise distinct such that $f(\varphi^{k_1}(x))=\dots=f(\varphi^{k_m}(x))$, then
    $$m_{\varphi,f}(x)=\ell_{\varphi,f}(x)\in \mathcal{L}_{X,\varphi,f}.$$
    In particular, it gives us a condition for some elements in $\mathcal{M}_{X,\varphi,f}$ to belong to $\mathcal{L}_{X,\varphi,f}.$ 
\end{itemize}

Let $n\geq 4$ be an integer. In \cite{LM2} it is proved that the portions of the classical spectra up to $\sqrt{n^2+4n}$, i.e., $\mathcal{L}\cap (-\infty, \sqrt{n^2+4n}]$ and $\mathcal{M}\cap (-\infty, \sqrt{n^2+4n}]$, are the dynamically defined spectra $\mathcal{L}_{\tilde{\varphi},\Lambda_n,\tilde{f}}$ and $\mathcal{M}_{\tilde{\varphi},\Lambda_n,\tilde{f}}$ associated with some diffeomorphism $\tilde{\varphi}$, a horseshoe $\Lambda_n$ and some differentiable function $\tilde{f}$.
More specifically, if $C_n=\{x=[0;a_1,a_2,...]: a_i\le n, \forall i\ge 1\}$ and $\tilde{C}_n=\{1,2,...,n\}+C_n$, we set $\Lambda_n=C_n\times \tilde{C}_n$ and
then consider $\tilde{\varphi}:\Lambda_n \rightarrow \Lambda_n$ given by
$$\tilde{\varphi}([0;a_1,a_2,...],[a_0;a_{-1},a_{-2},...])=([0;a_2,a_3,...],[a_1;a_0,a_{-1},...]),$$
which can be extended to a $C^{\infty}$ conservative diffeomorphism on a diffeomorphic copy of the 2-dimensional sphere $\mathbb{S}^2$. The real map is given by $\tilde{f}(x,y)=x+y$. 

With this result in mind, we can restate Gbur's theorem as:

\begin{theorem}
  For $n\geq 4$, $(\Lambda_n,\tilde{\varphi},\tilde{f})$ satisfies the property $G^*(3)$. 
\end{theorem}

Our main theorem is related to this result. Here we find some extensions of it by considering more general triples $(X,\varphi,f)$. The proof of our theorem will be divided into several sections.

\begin{theorem}\label{principal1}
Let $\varphi_0:S\rightarrow S$ be a $C^{\infinity}$-diffeomorphism of a compact Riemannian manifold $S$ with $\textit{dim}(S)=n$. Then we have 
\begin{enumerate}
    \item If $X\subset S$ is closed, $\varphi_0$-invariant and has measure zero, then there exists a residual set $\mathcal{R}\subset C^1(S,\mathbb{R})$ such that for $f\in\mathcal{R}$, $(X,\varphi_0,f)$ satisfies the property $G(n+1)$. In particular, this is true if $n=2$ and $\Lambda_0\subset S$ is a horseshoe for $\varphi_0$.
    \item If $X\subset S$ is closed and $\varphi_0$-invariant, then there exists a residual set $\mathcal{R}\subset C^1(S,\mathbb{R})$ such that for $f\in\mathcal{R}$, $(X,\varphi_0,f)$ satisfies the property $G(n+2)$. 
    \item If $X\subset S$ is closed and $\varphi_0$-invariant, $X\nsubseteq \textit{Per}(\varphi_0)$ and $HD(X)<1$, then there exists a residual set $\mathcal{R}\subset C^1(S,\mathbb{R})$ such that for $f\in\mathcal{R}$, $(X,\varphi_0,f)$ satisfies the property $G^*(2)$.
    \item If $\varphi_0$ is transitive and $\textit{Per}(\varphi_0)$ is countable, then we can find a residual set $\mathcal{R}\subset C^1(S,\mathbb{R})$ such that for $f\in\mathcal{R}$, $(S,\varphi_0,f)$ satisfies the property $G^*(n+2)$. In particular, this is true if $\varphi_0$ is transitive and Anosov or Kupka--Smale.
    \item Suppose $n=2$, $\Lambda_0\subset S$ is a horseshoe for $\varphi_0$ with $HD(\Lambda_0)>1$ and $\mathcal{U}$ is a $C^{\infty}$-neighborhood of $\varphi_0$ in the space $\textrm{Diff}^{\infty}(S)$ such that $\Lambda_0$ admits a continuation $\Lambda$ for every $\varphi\in\mathcal{U}$. Then, if $\mathcal{U}$ is sufficiently small, there is an open and dense set $\mathcal{U}^{*}\subset \mathcal{U}$ such that for $\varphi \in \mathcal{U}^{*}$, there is a residual set $\mathcal{R}_{\Lambda,\varphi}\subset C^1(S,\mathbb{R})$ such that for $f\in\mathcal{R}_{\Lambda,\varphi}$, $(\Lambda,\varphi,f)$ satisfies the property $G^*(3)$.
    \item In the context of the previous item, the set $\widetilde{\mathcal{R}}_{\Lambda,\varphi}\subset C^1(S,\mathbb{R})$ such that for $f\in\widetilde{\mathcal{R}}_{\Lambda,\varphi}$, $(\Lambda,\varphi,f)$ does not satisfy the property $G(2)$, can be taken to be open and dense.
\end{enumerate}
    
\end{theorem}

Additionally, we are interested in \emph{realization-like} theorems for compact sets: we try to determine when a non-empty compact subset of the real line is the Lagrange spectrum associated with some surface diffeomorphism with a horseshoe and a real function. In this direction, we have the following result: 

\begin{theorem}\label{principal2}
Given a non-empty compact set $K\subset \mathbb{R}$, it is possible to find a horseshoe $\Lambda$ with $HD(\Lambda)<1$ of some conservative diffeomorphism $\varphi:S\rightarrow S$, where $S$ is a surface, and a continuous function $f:S\rightarrow \mathbb{R}$ such that $\mathcal{L}_{\Lambda,\varphi,f}=K$.
\end{theorem}

\section{Preliminaries on regular Cantor sets and horseshoes}

\subsection{Regular Cantor sets and limit geometries}
Let $\mathcal{A}$ be a finite alphabet, $\mathcal{B}$ a subset of $\mathcal{A}^{2}$, and $\Sigma_{\mathcal{B}}$ the subshift of finite type of $\mathcal{A}^{\mathbb{Z}}$ with allowed transitions $\mathcal{B}$. We will always assume that $\Sigma_{\mathcal{B}}$ is topologically mixing, and that every letter in $\mathcal{A}$ occurs in $\Sigma_{\mathcal{B}}$.

An {\it expansive map of type\/} $\Sigma_{\mathcal{B}}$ is a map $g$ with the following properties:
\begin{itemize}

\item[(i)]  the domain of $g$ can be written as the disjoint union $\bigcup_{(a,b)\in\mathcal{B}}I(a,b)$, where for each $(a,b)$, $I(a,b)$ is a compact interval and given $a,a'\in \mathcal{A}$ with $a\neq a'$, the convex hull of $\{I(a,b):(a,b)\in \mathcal{B}\}$ is disjoint from the convex hull of $\{I(a',b):(a',b)\in \mathcal{B}\}$. Given $a\in \mathcal{A}$, we define $I(a)$ as the convex hull of $\{I(a,b):(a,b)\in \mathcal{B}\}$;
\item[(ii)] for each $(a,b) \in \mathcal{B}$, the restriction of $g$ to $I(a,b)$ is a smooth diffeomorphism onto $I(b)$
satisfying $|Dg(t)| > 1$ for all $t$.
\end{itemize} 
The {\it regular Cantor set\/} associated with $g$ is the maximal invariant set
$$K = \bigcap_{n\ge0} g^{-n}\bigg(\bigcup_{(a,b)\in\mathcal{B}} I(a,b)\bigg).$$

Let $\Sigma^+_{\mathcal{B}}$ and $\Sigma^-_{\mathcal{B}}$ be the unilateral subshifts associated with $\Sigma_{\mathcal{B}}$. There exists a unique homeomorphism $h\colon \Sigma^{+}_{\mathcal{B}} \to K$ such that
$$
h(\underline{a}) \in I(a_0), \text{ for } \underline{a} = (a_0,a_1,\dots) \in \Sigma^+_{\mathcal{B}}
\ \ \text{and} \ \ 
h\circ\sigma^+ =g \circ h,$$
where $\sigma^{+}\colon \Sigma_{\mathcal{B}}^{+} \to \Sigma_{\mathcal{B}}^{+}$ is defined as follows: $\sigma^{+}((a_{n})_{n\geq 0})=(a_{n+1})_{n\geq0}$.

For $(a,b)\in\mathcal{B}$, let $f_{a,b}=(g|_{I(a,b)})^{-1}.$
This is a contracting diffeomorphism from $I(b)$ onto $I(a,b)$. Analogously, if $\underline{a}=(a_{0},\cdots,a_{n})$ is a word of $\Sigma_{\mathcal{B}}$, we put $f_{\underline{a}}=f_{a_{0},a_{1}}\circ \cdots \circ f_{a_{n-1},a_{n}}$
which is a diffeomorphism from $I(a_{n})$ onto a subinterval of $I(a_{0})$ that we denote by $I(\underline{a})$. It has the property that, if $z$ is in the domain of $f_{\underline{a}}$, we have $f_{\underline{a}}(z)=h(\underline{a}h^{-1}(z)).$

Let $r>1$ be a real number. The space of $C^r$-expansive maps of type $\Sigma_{\mathcal{B}}$, endowed with the $C^r$-topology, will be denoted by $\Omega_{\Sigma_{\mathcal{B}}}^r$\,. The union $\Omega_{\Sigma_{\mathcal{B}}} = \bigcup_{r>1} \Omega_{\Sigma_{\mathcal{B}}}^r$ is endowed with the inductive limit topology.

We equip $\Sigma_{\mathcal{B}}^-$ with the following
ultrametric distance: for $\underline{\theta} \neq \underline{\widetilde\theta} \in \Sigma_{\mathcal{B}}^-$, set
\[ d(\underline{\theta},\underline{\widetilde\theta}) = \left\{ \begin{array}{lll}
         \ \ \ 1 & \ \   \mbox{if \ $\theta_0 \ne \widetilde{\theta}_0$}\\ 
         
       |I(\underline{\theta} \wedge \underline{\widetilde\theta})|& \ \ \mbox{otherwise}\end{array} \right., \] 
where $\underline{\theta} \wedge \underline{\widetilde\theta} = (\theta_{-n},\dots,\theta_0)$ if
$\widetilde\theta_{-j} = \theta_{-j}$ for $0 \le j \le n$ and $\widetilde\theta_{-(n+1)}
\ne \theta_{-(n+1)}$\,.

Now, let $\underline{\theta} \in \Sigma_{\mathcal{B}}^-$. Given $n > 0$, let $\underline{\theta}^n = (\theta_{-n},\dots,\theta_0)$, and let $B(\underline{\theta}^n)$ be the affine map from
$I(\underline{\theta}^n)$ onto $I(\theta_0)$ such that the diffeomorphism $k_n^{\underline{\theta}}
= B(\underline{\theta}^n) \circ f_{\underline{\theta}^n}$ is orientation preserving. It is a well-known result (cf. \cite{Sul87}) that there is a diffeomorphism $k^{\underline{\theta}} \in \text{Diff}_+^{\ r}(I(\theta_0))$ such that $k_n^{\underline{\theta}}$ converges to $k^{\underline{\theta}}$ in $\text{Diff}_{+}^{\ r'}(I(\theta_0))$, for any $r'< r$, uniformly in $\underline{\theta}$. The convergence is also uniform in a neighborhood of $g$ in $\Omega_{\Sigma_{\mathcal{B}}}^r$\,.

\subsection{Stable and unstable Cantor sets}
Let $\Lambda$ be a mixing horseshoe associated with a $C^{2}$-diffeomorphism $\varphi$ on a surface $S$ and fix a Markov partition $\{R_a\}_{a\in \mathcal{A}}$ of $\Lambda$ with sufficiently small diameter consisting of rectangles $R_a \sim I_a^s \times I_a^u$ delimited by compact pieces $I_a^s$, $I_a^u$, of stable and unstable manifolds of certain points of $\Lambda$, see \cite[Theorem 2, page 172]{PT93}. The set $\mathcal{B}\subset \mathcal{A}^{2}$ of admissible transitions consists of pairs $(a,b)$ such that $\varphi(R_a)\cap R_{b}\neq \emptyset$. The dynamics of $\varphi$ on $\Lambda$ is topologically conjugate to the subshift $\Sigma_{\mathcal{B}}$, namely, there is a homeomorphism $\Pi: \Lambda \to \Sigma_{\mathcal{B}}$ such that $\varphi\circ \Pi=\Pi\circ \sigma$ \cite[Chapter $10$]{Shub}.

The stable and unstable manifolds of $\Lambda$ can be extended to locally invariant $C^r$ foliations in a neighborhood of $\Lambda$ for some $r>1$. Using these foliations it is possible to define projections $\pi^s_a: R_a\rightarrow I^s_a\times \{i^u_a\}$ and $\pi^u_a: R_a\rightarrow \{i^s_a\} \times I^u_a$ of the rectangles onto the connected components $I^s_a\times \{i^u_a\}$ and $\{i^s_a\} \times I^u_a$ of the stable and unstable boundaries of $R_a$, where $i^u_a\in \partial I^u_a$ and $i^s_a\in \partial I^s_a$ are fixed arbitrarily. 

Given $(a,b)\in \mathcal{B}$, we have the sets $I_u(a,b)=\pi^u_a(R_a\cap \varphi^{-1}(R_{b}))$ and $I_s(b,a)=\pi^s_b(R_b\cap \varphi(R_{a}))$. For $a,b\in \mathcal{A}$, the convex hull of $\{I_u(a,b'):(a,b')\in \mathcal{B}\}$ is $I_u(a)=\pi^u_a(R_a)$ and the convex hull of $\{I_s(b,a'):(a',b)\in \mathcal{B}\}$ is $I_s(b)=\pi^s_b(R_b)$. Moreover, we will think of the intervals $I_u(a)$, resp. $I_s(b)$, as lying inside an abstract line so that it makes sense to order them.

Given $(a,b)\in \mathcal{B}$, the $C^r$-expanding map $g_u$ in $I_u(a,b)$ is given by $g_u(\pi^u_a(x))=\pi^u_b(\varphi(x))$ and the $C^r$-expanding map $g_s$ in $I_s(b,a)$ is given by $g_s(\pi^s_b(y))=\pi^s_a(\varphi^{-1}(y))$. In this way, we have the unstable and stable Cantor sets
$$K^u=\bigcap_{n\ge0} g_u^{-n}\bigg(\bigcup_{(a,b)\in\mathcal{B}} I_u(a,b)\bigg)=\bigcup_{a\in \mathcal{A}}\pi^u_a(\Lambda\cap R_a)$$
and
$$K^s=\bigcap_{n\ge0} g_s^{-n}\bigg(\bigcup_{(a,b)\in\mathcal{B}} I_s(b,a)\bigg)=\bigcup_{b\in \mathcal{A}}\pi^s_b(\Lambda\cap R_b).$$

The horseshoe $\Lambda$ is locally the product of two sets $I_u(a,b)\cap K^u$ and $I_s(a,b')\cap K^s$, where $(a,b),(b',a)\in \mathcal{B}$. Since the Hausdorff dimension 
of a product of regular Cantor sets is locally constant and equal to $HD(K^s\times K^u)=HD(K^s)+HD(K^u)$, we conclude that $HD(\Lambda)=HD(K^s)+HD(K^u)$ (cf. \cite[Chapter 4]{PT93}).

\section{Conclusions for general sets}

In this section, we show that, generically in the choice of the real differentiable function, the dimension of the ambient space allows us to find suitable integers for which the property holds. In particular, we prove that, for horseshoes in dimension $2$, the property $G(3)$ holds generically.

\begin{theorem}\label{Gn+1general}
  Let $\varphi_0:S\rightarrow S$ be a diffeomorphism of a compact Riemannian manifold $S$ with $\textit{dim}(S)=n$. If $X\subset S$ is closed, $\varphi_0$-invariant and has measure zero, then there exists a residual set $\mathcal{R}\subset C^1(S,\mathbb{R})$ such that for $f\in\mathcal{R}$, $(X,\varphi_0,f)$ satisfies the property $G(n+1)$. In particular, this is true if $n=2$ and $X=\Lambda_0$ is a horseshoe for $\varphi_0$.
\end{theorem}
\begin{proof}
    Given $f\in C^1(S,\mathbb{R})$, $p\in X$ non-periodic, and $k_1,\dots,k_{n+1}\in \mathbb{Z}$ pairwise distinct, it is possible to find a compact disk $U_p$ centered at $p$ such that the sets $\varphi_0^{k_1}(U_p),\dots, \varphi_0^{k_{n+1}}(U_p) $ are pairwise disjoint and there exist bump functions $\lambda_i$, $i=1,\dots,n+1$, such that their supports, $\textit{supp}\ \lambda_i $, are pairwise disjoint and $\lambda_i|_{\varphi_0^{k_i}(U_p) }\equiv 1$. Consider the function $\Psi:U_p\times \mathbb{R}\rightarrow \mathbb{R}^{n+1}$ given by
    $$\Psi(x,v)=(f(\varphi_0^{k_1}(x)),\dots ,f(\varphi_0^{k_{n+1}}(x)))-(v,\dots,v),$$
    which is differentiable. Moreover, as the set $(U_p\cap X)\times \mathbb{R}$ has measure zero in $U_p\times \mathbb{R}$  and $\Psi(U_p\times \mathbb{R})\subset \mathbb{R}^{n+1}$, $\Psi((U_p\cap X)\times \mathbb{R})$ has measure zero in $\mathbb{R}^{n+1}$. Then we can find $(\epsilon_1,\dots,\epsilon_{n+1})$ of arbitrarily small norm such that $(\epsilon_1,\dots,\epsilon_{n+1})\notin \Psi((U_p\cap X)\times \mathbb{R})$. 
    Define $\tilde{f}=f-\Sigma_{i=1}^{n+1}\epsilon_i\cdot\lambda_i$, which is arbitrarily $C^1$-close to $f$, and for $x\in U_p\cap X$
    $$(\tilde{f}(\varphi_0^{k_1}(x)),\dots,\tilde{f}(\varphi_0^{k_{n+1}}(x)))=(f(\varphi_0^{k_1}(x))-\epsilon_1,\dots,f(\varphi_0^{k_{n+1}}(x))-\epsilon_{n+1})\notin \triangle,$$
    where $\triangle\subset \mathbb{R}^{n+1}$ denotes the diagonal set. As $U_p\cap X$ is compact, the property "$\{(g(\varphi_0^{k_1}(x)),\dots,g(\varphi_0^{k_{n+1}}(x))) :x\in U_p\cap X\}\cap \triangle=\emptyset$" is open in $C^1(S,\mathbb{R})$. Therefore, we have a residual set 
    $$\mathcal{R}_p=\bigcap\limits_{\substack{k_1,\dots,k_{n+1}\in \mathbb{Z}\\ k_i\neq k_j,\ i\neq j}} \{ g\in C^1(S,\mathbb{R}): \{(g(\varphi_0^{k_1}(x)),\dots,g(\varphi_0^{k_{n+1}}(x))) :x\in U_p\cap X\}\cap \triangle=\emptyset  \}.$$
    As the collection $\{\textit{int}\ U_p \}_{p\in X\setminus \textit{Per}(\varphi_0)}$ covers the space $X\setminus \textit{Per}(\varphi_0)\subset X$ (which is a Lindelöf space), we can find a countable subset $\mathcal{X}\subset X\setminus \textit{Per}(\varphi_0)$ such that $\{\textit{int}\ U_p \}_{p\in \mathcal{X}}$ also covers $X\setminus \textit{Per}(\varphi_0)$. We can set  $\mathcal{R}=\bigcap_{p\in\mathcal{X}}\mathcal{R}_p$. This set is such that given $f\in \mathcal{R}$, $k_1,\dots,k_{n+1}\in \mathbb{Z}$ pairwise distinct and $q\in X\setminus \textit{Per}(\varphi_0)$, we can find $p\in \mathcal{X}$ such that $q\in U_p$ and, as $f\in \mathcal{R}_p$, 
    $ (f(\varphi_0^{k_1}(q)),\dots,f(\varphi_0^{k_{n+1}}(q)))\notin \triangle$, or, in other words, it is not possible that $f(\varphi_0^{k_1}(q))= \dots=f(\varphi_0^{k_{n+1}}(q))$. This finishes the proof of the theorem.

    If $n=2$ and $\Lambda_0\subset S$ is a horseshoe for $\varphi_0$, then $\Lambda_0$ is locally the product of two regular Cantor sets with Hausdorff dimension less than $1$, and then it has measure zero.
    
\end{proof}

\begin{theorem}\label{Gn+2general}
  Let $\varphi_0:S\rightarrow S$ be a diffeomorphism of a compact Riemannian manifold $S$ with $\textit{dim}(S)=n$. If $X\subset S$ is closed and $\varphi_0$-invariant, then there exists a residual set $\mathcal{R}\subset C^1(S,\mathbb{R})$ such that for $f\in\mathcal{R}$, $(X,\varphi_0,f)$ satisfies the property $G(n+2)$.
\end{theorem}

\begin{proof}
    The proof is similar to that of Theorem \ref{Gn+1general}, so we do not write all the details. In this case, given $p\in X$ non-periodic and $k_1,\dots,k_{n+2}\in \mathbb{Z}$ pairwise distinct, we consider a small compact disk $U_p$ centered at $p$ and define the function $\Psi:U_p\times \mathbb{R}\rightarrow \mathbb{R}^{n+2}$ given by
    $$\Psi(x,v)=(f(\varphi_0^{k_1}(x)),\dots ,f(\varphi_0^{k_{n+2}}(x)))-(v,\dots,v).$$ 
    Since $U_p\times\mathbb{R}$ is an $(n+1)$-dimensional manifold, its image $\Psi(U_p\times\mathbb{R})$ has measure zero in $\mathbb{R}^{n+2}$. Hence $\Psi((U_p\cap X)\times \mathbb{R})\subset\Psi(U_p\times \mathbb{R})$ also has measure zero in $\mathbb{R}^{n+2}$, and we can conclude as before.
    
\end{proof}

\section{$G^*(2)$ for sets with Hausdorff dimension less than $1$}

The theorem of this section shows that when $HD(X)<1$, the number $m=\textit{dim}(S)+1$ in Theorem \ref{Gn+1general} can be improved to $m=2$.

\begin{theorem}\label{G(2)less1}
    Let $\varphi_0:S\rightarrow S$ be a diffeomorphism of a compact Riemannian manifold $S$. If $X\subset S$ is closed, $\varphi_0$-invariant and $HD(X)<1$, then there exists a residual set $\mathcal{R}\subset C^1(S,\mathbb{R})$ such that for $f\in \mathcal{R}$ and $x\in X\setminus \textit{Per}(\varphi_0)$, $f|_{\mathcal{O}(x)}$ is injective.
\end{theorem}
\begin{proof}
    Given $x\in X\setminus \textit{Per}(\varphi_0)$ and $k\in \mathbb{Z}\setminus \{0\}$, consider a compact neighborhood $U_k(x)$ and a bump function $\lambda_{\varphi_0^k(x)}$ such that $\varphi_0^k(U_k(x))\subset \lambda_{\varphi_0^k(x)}^{-1}(\{1\})$ and $U_k(x)\cap \textit{supp}\ \lambda_{\varphi_0^k(x)}=\emptyset$. Under these conditions, the set $\mathcal{R}_{x,k}=\{f\in C^1(S,\mathbb{R}):0\notin (f-f\circ \varphi_0^k)(U_k(x)\cap X) \}$ is open and dense: as $U_k(x)\cap X$ is compact, the set is open. It is also dense because $HD((f-f\circ \varphi_0^k)(U_k(x)\cap X))\leq HD(X)<1$ and then, given $\epsilon>0$ arbitrarily small such that $\epsilon\notin (f-f\circ \varphi_0^k)(U_k(x)\cap X)$ one has for $\tilde{f}=f+\epsilon\cdot \lambda_{\varphi_0^k(x)}$ that $0\notin(\tilde{f}-\tilde{f}\circ \varphi_0^k)(U_k(x)\cap X) $ since for $y\in U_k(x)\cap X$, $(\tilde{f}-\tilde{f}\circ \varphi_0^k)(y)=f(y)-f(\varphi_0^k(y))-\epsilon\neq 0$.

    As $X\setminus \textit{Per}(\varphi_0)$ is a Lindelöf space, given $k\in \mathbb{Z}\setminus \{0\}$, there is a countable set $\{x^k_r \}_{r\in\mathbb{N}}\subset X\setminus \textit{Per}(\varphi_0)$ such that $\{U_k(x^k_r) \}_{r\in\mathbb{N}}$ covers $X\setminus \textit{Per}(\varphi_0)$. The set 
    $$\mathcal{R}=\bigcap_{k\in\mathbb{Z}\setminus\{0\}}\bigcap_{r\in\mathbb{N}}\mathcal{R}_{x^k_r,k}$$
    is residual and given $f\in\mathcal{R}$, $x\in X\setminus \textit{Per}(\varphi_0)$, $j\in\mathbb{Z}$ and $k\in \mathbb{Z}\setminus \{0\}$, we can find $r\in \mathbb{N}$ such that $\varphi_0^j(x)\in U_k(x^k_r)$. As $f\in \mathcal{R}_{x^k_r,k}$ one concludes that $f(\varphi_0^j(x))\neq f(\varphi_0^k(\varphi_0^j(x)))=f(\varphi_0^{j+k}(x))$. The result follows from this.
    
\end{proof}

\begin{corollary}
 Let $\varphi_0:S\rightarrow S$ be a diffeomorphism of a compact Riemannian manifold $S$. If $X\subset S$ is closed and $\varphi_0$-invariant, $X\nsubseteq \textit{Per}(\varphi_0)$ and $HD(X)<1$, then there exists a residual set $\mathcal{R}\subset C^1(S,\mathbb{R})$ such that for $f\in\mathcal{R}$, $(X,\varphi_0,f)$ satisfies the property $G^*(2)$.
\end{corollary}
\begin{proof}
By Theorem \ref{G(2)less1}, given $k_1,k_2\in\mathbb{Z}$ with $k_1\neq k_2$ and $x\in X\setminus \textit{Per}(\varphi_0)$, it is not possible that $f(\varphi_0^{k_1}(x))= f(\varphi_0^{k_2}(x))$. Thus,  $(X,\varphi_0,f)$ satisfies the property $G(2)$ and as $X\nsubseteq \textit{Per}(\varphi_0)$, $(X,\varphi_0,f)$ satisfies the property $G^*(2)$.
\end{proof}

\section{Conclusions when $X=S$}

In this section, we show that if $\varphi_0:S\rightarrow S$ is transitive and $\textit{Per}(\varphi_0)$ is countable, then, for a typical real function $f$, $(S,\varphi_0,f)$ satisfies the property $G^*(n+2)$, where $\textit{dim}(S)=n$. 

Given $p\in \textit{Per}(\varphi_0)$, we denote its period by $\bar{p}$. 

\begin{lemma}\label{R12}
Let $\varphi_0:S\rightarrow S$ be a diffeomorphism of a compact Riemannian manifold $S$. If $X\subset S$ is closed, $\varphi_0$-invariant and such that $\textit{Per}(\varphi_0|_X)$ is countable, then there exists a residual set $\mathcal{R}_{X,\varphi_0}\subset C^1(S,\mathbb{R})$ such that, given $f\in \mathcal{R}_{X,\varphi_0}$, $p\in \textit{Per}(\varphi_0|_X)$ and $k\in \mathbb{Z}\setminus \bar{p}\cdot\mathbb{Z}$, one has $f(\varphi_0^k(p))\neq f(p)$.
\end{lemma}

\begin{proof}
Given $p\in \textit{Per}(\varphi_0|_X)$ and $k\in \mathbb{Z}\setminus \bar{p}\cdot\mathbb{Z}$, define $\mathcal{R}_{p,k}=\{f\in C^1(S,\mathbb{R}): (f\circ\varphi_0^k-f)(p)\neq 0 \}$. The set $\mathcal{R}_{p,k}$ is clearly open. It is also dense because $\varphi_0^k(p)\neq p$, so we can consider a bump function $\lambda_p$ with $\varphi_0^k(p)\notin \textit{supp}\ \lambda_p$ and $\lambda_p(p)=1$. Then for $\epsilon>0$ of small norm, the function $\tilde{f}=f+\epsilon\cdot \lambda_p$ is $C^1$-close to $f$ and satisfies $\tilde{f}(\varphi_0^k(p))=f(\varphi_0^k(p))$, $\tilde{f}(p)=f(p)+\epsilon$. Thus, we can take 
$$\mathcal{R}_{X,\varphi_0}=\bigcap_{p\in \textit{Per}(\varphi_0|_X)}\bigcap_{k\in \mathbb{Z}\setminus \bar{p}\cdot\mathbb{Z}}\mathcal{R}_{p,k}.$$
\end{proof}
Fix a transitive diffeomorphism $\varphi_0$ of $S$ such that $\textit{Per}(\varphi_0)$ is countable. Consider a point $q\in S$ whose orbit is dense, that is, $\overline{\mathcal{O}(q)}=S$. Given $f\in C^1(S,\mathbb{R})$ and $k_1,\dots,k_{n+1}\in \mathbb{Z}$ pairwise distinct, define $F^f_{k_1,\dots,k_{n+1}}:S\rightarrow \mathbb{R}^n$ by $$F^f_{k_1,\dots,k_{n+1}}(x)=(f(\varphi_0^{k_1}(x))-f(\varphi_0^{k_2}(x)),\dots,f(\varphi_0^{k_1}(x))-f(\varphi_0^{k_{n+1}}(x))).$$ 

\begin{lemma}\label{R22}
The set $\mathcal{R}_2$ of the functions $f\in C^r(S,\mathbb{R})$, $r\geq 1$, such that for all $k_1,\dots,k_{n+1}\in \mathbb{Z}$ pairwise distinct $\textit{det} (J F^f_{k_1,\dots,k_{n+1}}(q))\neq 0$, is residual.  
\end{lemma}

\begin{proof}
 It is enough to show that given $k_1,\dots,k_{n+1}\in \mathbb{Z}$ pairwise distinct, the set of functions $f\in C^r(S,\mathbb{R})$ such that $\textit{det} (J F^f_{k_1,\dots,k_{n+1}}(q))\neq 0$ is open and dense. 

The set is clearly open. To see the density, note first that the points $\varphi_0^n(q)$, $n\in \mathbb{Z}$, are pairwise distinct. Then, we can find a local chart $\Psi:U(q)\rightarrow \mathbb{R}^2$ at $q$ such that $\varphi_0^{k_j-k_i}(U(q))\cap U(q)=\emptyset$ for $j=1,\dots,n+1$, $i=2,\dots, n+1$ and $i\neq j$. We will compute partial derivatives with respect to this chart.

Take a bump function $\lambda$ such that $\textit{supp}\ \lambda\subset U(q)$. Given $v_i\in \mathbb{R}^n$, $i=2,\dots, n+1$, consider the function $f_i(\cdot)=<v_i,((\lambda\cdot\Psi)\circ \varphi_0^{-k_i})(\cdot)>$. Then, for $j=1,\dots,n+1$, $i=2,\dots, n+1$ and $x$ close to $q$, one has
$$f_i\circ \varphi_0^{k_j}(x)=<v_i,\lambda(\varphi_0^{k_j-k_i}(x))\cdot\Psi(\varphi_0^{k_j-k_i}(x))>=<v_i,\Psi(x)>\delta_{i,j},$$
and from this we conclude that $\nabla (f_i\circ \varphi_0^{k_j})(q)=\delta_{i,j}v_i$.

Given $\epsilon>0$ and $v_i$, $i=2,\dots,n+1$, define  $\tilde{f}=f+\Sigma_{i=2}^{n+1}f_i$. Then
 \begin{eqnarray*}
\textit{det}(J F^{\tilde{f}}_{k_1,\dots,k_{n+1}}(q))&=& \textit{det}  \begin{pmatrix}
\nabla (\tilde{f}\circ \varphi_0^{k_1})(q)-\nabla (\tilde{f}\circ \varphi_0^{k_2})(q)  \\
\vdots \\
\nabla (\tilde{f}\circ \varphi_0^{k_1})(q)-\nabla (\tilde{f}\circ \varphi_0^{k_{n+1}})(q) 
\end{pmatrix}\\&=& \textit{det}\begin{pmatrix}
\nabla (f\circ \varphi_0^{k_1})(q)-\nabla (f\circ \varphi_0^{k_2})(q)-v_2  \\
\vdots \\
\nabla (f\circ \varphi_0^{k_1})(q)-\nabla (f\circ \varphi_0^{k_{n+1}})(q)-v_{n+1}
\end{pmatrix} \\&=& \textit{det}\left(J F^f_{k_1,\dots,k_{n+1}}(q)- \begin{pmatrix}
v_2  \\
\vdots \\
v_{n+1}
\end{pmatrix}\right ).
 \end{eqnarray*}
Thus, by choosing $v_i$, $i=2,\dots,n+1$, properly, $\tilde{f}$ is an $\epsilon$-perturbation of $f$ with $\textit{det} (J F^{\tilde{f}}_{k_1,\dots,k_{n+1}}(q))\neq 0$. This finishes the proof of the lemma.
\end{proof}

\begin{lemma}\label{R32}
The set $\mathcal{R}_3$ of the functions $f\in C^1(S,\mathbb{R})$ such that there are $k_1,\dots,k_{n+1}\in \mathbb{Z}$ pairwise distinct and some $x\in S$ which is not a periodic point with period dividing $|k_1-k_2|$, with $F^f_{k_1,\dots,k_{n+1}}(x)=(0,0)$ and  $\textit{det}(J F^f_{k_1,\dots,k_{n+1}}(x))\neq 0$, is open and dense.
\end{lemma}

\begin{proof}
 Take $r=2$ in Lemma \ref{R22} and consider $f\in \mathcal{R}_2\cap \mathcal{M}$, where $\mathcal{M}$ is the set of Morse functions. As $f$ is not constant, we have that $\textit{int}(f(S))\neq \emptyset$, so we can find $c\in f(S)\setminus f(\textit{crit}(f))$. Thus, $f$ is a submersion at each point $x\in f^{-1}(\{c\})$ and by the regular level set theorem, $f^{-1}(\{c\})$ contains a curve, so we can take $n+1$ distinct points $x_1,\dots,x_{n+1}\in f^{-1}(\{c\})$. 
 
 Consider $n$ pairwise disjoint neighborhoods $U(x_2),\dots, U(x_{n+1})$ of $x_2,\dots, x_{n+1}$, respectively, that do not contain $x_1$ in their closure and $n$ bump functions $\lambda_i$ such that $\textit{supp}\ \lambda_i\subset U(x_i)$ and $x_i\in \textit{int}\ \lambda_i^{-1}(\{1\})$, for $i=2,\dots,n+1$. Given $\epsilon>0$, take $\delta>0$ such that for $\eta$ with $|\eta|<\delta$, the function $\eta\cdot \lambda_i$, $i=2,\dots,n+1$, is $\frac{\epsilon}{n}$-close to the constant function with value equal to $0$.

 Let $k_1,\dots,k_{n+1}\in \mathbb{Z}$ be such that $\varphi_0^{k_1}(q)\notin \bigcup_{i=2}^{n+1}U(x_i)$, $\varphi_0^{k_i}(q)\in \lambda_i^{-1}(\{1\})$ and $|f(\varphi_0^{k_1}(q))-f(\varphi_0^{k_i}(q))|<\delta$ for $i=2,\dots, n+1$. Note that this automatically implies that $k_1,\dots,k_{n+1}\in \mathbb{Z}$ are pairwise distinct. Then, the function 
$$\tilde{f}=f+\sum_{i=2}^{n+1}(f(\varphi_0^{k_1}(q))-f(\varphi_0^{k_i}(q)))\cdot \lambda_i$$
is $\epsilon$-close to $f$ with $\tilde{f}(\varphi_0^{k_1}(q))=f(\varphi_0^{k_1}(q))$ and $\tilde{f}(\varphi_0^{k_i}(q))=f(\varphi_0^{k_i}(q))+(f(\varphi_0^{k_1}(q))-f(\varphi_0^{k_i}(q)))=f(\varphi_0^{k_1}(q))$, for $i=2,\dots, n+1$. In other words, $F^{\tilde{f}}_{k_1,\dots,k_{n+1}}(q)=(0,\dots ,0)$. By Lemma \ref{R22}, we have that $\textit{det} (J F^f_{k_1,\dots,k_{n+1}}(q))\neq 0$, so  $\textit{det} (J F^{\tilde{f}}_{k_1,\dots,k_{n+1}}(q))\neq 0$, if $\epsilon$ is sufficiently small. As $q$ is not periodic, we conclude that the set $\mathcal{R}^{'}_3\subset C^2(S,\mathbb{R})$, defined with the same conditions as $\mathcal{R}_3$, is dense in $C^2(S,\mathbb{R})$ and hence it is also dense in $C^1(S,\mathbb{R})$. From this, we conclude that $\mathcal{R}_3$ is dense.

The set is open because if $f\in \mathcal{R}_3$ has associated the integers $k_1,\dots,k_{n+1}$, then by the inverse function theorem there is a neighborhood $V$ of $(0,\dots,0)$ such that for $\tilde{f}$ close to $f$, $(F^{\tilde{f}}_{k_1,\dots,k_{n+1}})^{-1}$ is defined on $V$ and for $y\in (F^{\tilde{f}}_{k_1,\dots,k_{n+1}})^{-1}(V)$,  $\textit{det} (J F^{\tilde{f}}_{k_1,\dots,k_{n+1}}\\ (y))\neq 0$ and $y$ is not a periodic point with period dividing $|k_1-k_2|$. Thus, in this situation, $x_{\tilde{f}}=(F^{\tilde{f}}_{k_1,\dots,k_{n+1}})^{-1}(0,\dots, 0)$ satisfies the conditions of the lemma.
\end{proof}

\begin{theorem}\label{noG(n+1)}
If $\varphi_0:S\rightarrow S$ is transitive and $\textit{Per}(\varphi_0)$ is countable, then we can find a residual set $\mathcal{R}\subset C^1(S,\mathbb{R})$ such that for $f\in\mathcal{R}$, $(S,\varphi_0,f)$ does not satisfy the property $G(n+1)$.  
\end{theorem}

\begin{proof}
    Define $\mathcal{R}=\mathcal{R}_1\cap \mathcal{R}_3$ where $\mathcal{R}_1=\mathcal{R}_{S,\varphi_0}$ and $\mathcal{R}_3$ are given in Lemmas \ref{R12} and \ref{R32}, respectively. Given $f\in \mathcal{R}$, by Lemma \ref{R32}, there are $k_1,\dots,k_{n+1}\in \mathbb{Z}$ pairwise distinct and $x\in S$ which is not a periodic point with period dividing $|k_1-k_2|$, with $F^f_{k_1,\dots,k_{n+1}}(x)=(0,\dots, 0)$. From the definition of $F^f_{k_1,\dots,k_{n+1}}$, one has $f(\varphi_0^{k_1}(x))=\dots=f(\varphi_0^{k_{n+1}}(x))$. 

    We claim that $x\notin \textit{Per}(\varphi_0)$ because otherwise the period of $\varphi_0^{k_1}(x)$ (equal to the period of $x$) does not divide $|k_1-k_2|$ and then by Lemma \ref{R12}
    $$f(\varphi_0^{k_1}(x))\neq f(\varphi_0^{k_2-k_1}(\varphi_0^{k_1}(x)))=f(\varphi_0^{k_2}(x))$$ 
     which is absurd.
\end{proof}

\begin{corollary}
 If $\varphi_0:S\rightarrow S$ is transitive and $\textit{Per}(\varphi_0)$ is countable, then we can find a residual set $\mathcal{R}\subset C^1(S,\mathbb{R})$ such that for $f\in\mathcal{R}$, $(S,\varphi_0,f)$ satisfies the property $G^*(n+2)$. In particular, this is true if $\varphi_0$ is transitive and Anosov or Kupka--Smale.   
\end{corollary}
\begin{proof}
Intersect the residual sets given in Theorems \ref{Gn+2general} and \ref{noG(n+1)} to conclude. If $\varphi_0$ is Anosov or Kupka--Smale, given $n\in \mathbb{N}$, the set of periodic points of period $n$ is a closed set that must be finite because hyperbolic fixed points of $\varphi_0^n$ are isolated. We conclude that the set $\textit{Per}(\varphi_0)$ has to be countable.

\end{proof}

\section{$G(2)$ for horseshoes of surface diffeomorphisms with Hausdorff dimension greater than $1$}

In this section, we assume that $\textit{dim}(S)=2$ and prove that, if the Hausdorff dimension of the horseshoe is greater than $1$, then for a typical choice of the diffeomorphism and of the real function the number $m=3$ in Theorem \ref{Gn+1general} is optimal.

\subsection{Intersection of regular Cantor sets and interior of the image of horseshoes by real functions}

In this subsection, we give a condition for the image of a horseshoe under a ``typical'' real function to have non-empty interior.

Let $r \in [1,+\infty]$.\footnote{In \cite{MY}, $r \in (1,+\infty]$ is considered, but all the definitions and results can be obtained by considering $r\in [1,+\infty]$.} Given $(\mathcal{A},\mathcal{B},\Sigma_{\mathcal{B}},g)$ defining a regular Cantor set $K$ and $a \in \mathcal{A}$, denote by $\mathcal{P}^{r}(a)$ the space of $C^r$-embeddings of $I(a)$ into $\mathbb{R}$, endowed with the $C^r$-topology. We consider $\mathcal{P}(a) = \bigcup_{r\geq 1} {\mathcal{P}}^r(a)$ endowed with the inductive limit topology. Define $\mathcal{P} = \bigcup_{a\in \mathcal{A}}\mathcal{P}(a)$.

\noindent Let $\mathbb{A} =\{(\underline{\theta}, A)\}$, where $\underline{\theta} \in \Sigma_{\mathcal{B}}^-$ and $A$ is now an {\it affine\/} embedding of $I(\theta_0)$ into $\mathbb{R}$. We have a canonical map 
\begin{eqnarray*}
\mathbb{A} & \to & \mathcal{P}^r = \bigcup_{\mathcal{A}} \mathcal{P}^r(a)\\
(\underline{\theta},A) &\mapsto & A\circ k^{\underline{\theta}} \ \ (\in {\mathcal{P}}^r(\theta_0)).
\end{eqnarray*}
Now assume that we are given another set of data $(\mathcal{A}',\mathcal{B}',\Sigma_{\mathcal{B}'},g')$ defining a regular Cantor set $K'$. A pair $(h,h')\in \mathcal{P}(a)\times \mathcal{P} '(a')$ is called a \textit{configuration} for $K\cap I(a)$, $K'\cap I(a')$. Actually, rather than working in the product $\mathcal{P} \times {\mathcal{P}}'$, it is better to go to the quotient $Q$ by the diagonal action of the affine group $\textit{Aff}\ (\mathbb{R})$. Elements of $Q$ are called {\it smooth relative configurations\/} for $K\cap I(a)$, $K'\cap I(a')$.

 We say that a smooth configuration $(h,h')$ for $K\cap I(a)$, $K'\cap I(a')$ is
\begin{itemize}
\item \textit{intersecting} if $h(K\cap I(\underline{a})) \cap h'(K'\cap I(\underline{a}')) \neq \emptyset$;
\item \textit{stably intersecting} if it is still intersecting when we perturb it in $\mathcal{P}\times\mathcal{P}'$ and we also perturb $(g,g')$ in $\Omega_{\Sigma_{\mathcal{B}}} \times \Omega_{\Sigma_{\mathcal{B}'}}$.
\end{itemize}
All these definitions are invariant under the action of the affine group, and therefore make sense for smooth relative configurations.

Consider the spaces $\mathbb{A}$ and ${\mathbb{A}}'$ associated with the limit geometries of $g$ and $g'$, respectively. We denote by $\mathcal{C}$ the quotient of $\mathbb{A}\times{\mathbb{A}}'$ by the diagonal action on the left of the affine group. An element of $\mathcal{C}$, represented by $(\underline{\theta},A) \in \mathbb{A}$,\,\, $(\underline{\theta}', A') \in {\mathbb{A}}'$, is called a relative configuration of the limit geometries determined by $\underline{\theta}$, $\underline{\theta}'$. We have canonical maps $\mathbb{A}\times{\mathbb{A}}'\rightarrow \mathcal{P}\times{\mathcal{P}}'$ and $\mathcal{C} \rightarrow Q$ which allow us to define intersecting and stably intersecting configurations at the level of $\mathbb{A}\times{\mathbb{A}}'$ or $\mathcal{C}$.

We consider the following subset $V$ of $\Omega_{\Sigma_{\mathcal{B}}} \times \Omega_{\Sigma_{\mathcal{B}'}}$. A pair $(g, g')$ belongs to $V$ if for any $[(\underline{\theta},A), (\underline{\theta}',A')] \in \mathbb{A} \times {\mathbb{A}}'$ there is a translation $R_t$ ($t$ in $\mathbb{R}$) such that $(R_t\circ A \circ k^{\underline{\theta}}, A'\circ k^{\prime\underline{\theta}'})$ is a stably intersecting configuration. In \cite{MY}, it is shown that the set $V$ is open in $\Omega_{\Sigma_{\mathcal{B}}}\times\Omega_{\Sigma_{\mathcal{B}'}}$, and $V \cap (\Omega_{\Sigma_{\mathcal{B}}}^\infty \times \Omega_{\Sigma_{\mathcal{B}'}}^\infty)$ is dense (for the $C^\infty$-topology) in the set $\{(g,g')\in \Omega_{\Sigma_{\mathcal{B}}}\times\Omega_{\Sigma_{\mathcal{B}'}}: HD(K) + HD(K') > 1\}$.

\begin{definition}
Let $K$, $K'$ be two regular Cantor sets with $HD(K)+HD(K')>1$. Given an open set $W\subset \mathbb{R}^2$ with $W\cap (K\times K')\neq \emptyset$, we say that a non-trivial interval $I\subset \mathbb{R}$ is an $(f,W)$-interval for a $C^{1}$-function $f \colon U \to \mathbb{R}$, where $W\subset U$, if $I\subset \tilde{f}(W\cap (K\times K'))$ whenever $\tilde{f}|_{W}$ is $C^{1}$-close to $f|_W$. 
\end{definition}

\begin{remark}\label{remarkestable1}
    It follows from the definition that if $I\subset \mathbb{R}$ is an $(f,W)$-interval then it is also an $(\tilde{f},W)$-interval if $\tilde{f}|_W$ is $C^{1}$-close to $f|_W$. 
\end{remark}

Keeping the previous notation, we have the following theorem from \cite{MR2}:

\begin{theorem}\label{estable1}
Let $K$, $K'$ be two regular Cantor sets with expanding maps $g$, $g'$. Suppose that $HD(K)+HD(K')>1$ and $(g,g')\in V$. Let $f$ be a $C^{1}$-function $f \colon U \to \mathbb{R}$ with $K\times K'\subset U\subset {\mathbb{R}}^{2}$ such that, at some point $(x_1,x_2)\in K\times K'$, its gradient is not parallel to either of the two coordinate axes. Then, given a neighborhood $W\subset U$ of $(x_1,x_2)\in K\times K'$, there exists an $(f, W)$-interval. 
\end{theorem}

Let $\varphi_0$ be a smooth diffeomorphism of a surface $S$ having a horseshoe $\Lambda_0$. Denote by $\mathcal{U}$ a  $C^{\infty}$-neighborhood of $\varphi_0$ in the space $\textrm{Diff}^{\infty}(S)$ of smooth diffeomorphisms of $S$ such that $\Lambda_0$ admits a continuation $\Lambda$ for every $\varphi\in\mathcal{U}$. A fundamental result due to Moreira and Yoccoz \cite{MY-10} on the existence of elements $\varphi\in\mathcal{U}$ such that the pair of expanding maps $(g_u, g_s)$, defining the regular Cantor sets $(K^u,K^s)$, belongs to $V$ is the following:

\begin{theorem}\label{gugu1}
Suppose that the sum of the Hausdorff dimensions of the regular Cantor sets $K^u$ and $K^s$ defined by $g_u$ and $g_s$ is greater than $1$. Then, if the neighborhood $\mathcal{U}$ of $\varphi_{0}$ in $\textit{Diff}\ ^{\infty}(S)$ is sufficiently small, there is an open and dense set $\mathcal{U}^{*}\subset \mathcal{U}$ such that for $\varphi \in \mathcal{U}^{*}$ the corresponding pair of expanding maps $(g_u,g_s)$ belongs to $V$.
\end{theorem}

\subsection{Proof of the main theorem of the section}

Given a smooth diffeomorphism $\varphi_0:S\rightarrow S$ of a surface $S$, having a horseshoe $\Lambda_0$, consider $\varphi\in \mathcal{U}^{*}$, where $\mathcal{U}^{*}$ is given in Theorem \ref{gugu1}, and fix some $q\in \Lambda$ with $\overline{\mathcal{O}(q)}=\Lambda$. Given $p\in \textit{Per}(\varphi)$, we denote its period by $\bar{p}$. 

\begin{lemma}\label{R1}
    There exists a residual set $\mathcal{R}^1_{\Lambda,\varphi}\subset C^1(S,\mathbb{R})$ such that, given $f\in \mathcal{R}^1_{\Lambda,\varphi}$, $p\in \textit{Per}(\varphi|_{\Lambda})$ and $k\in \mathbb{Z}\setminus \bar{p}\cdot\mathbb{Z}$, one has $f(\varphi^k(p))\neq f(p)$.
\end{lemma}

\begin{proof}
Since $\textit{Per}(\varphi|_{\Lambda})$ is countable, Lemma \ref{R12} applies, and the conclusion follows.
\end{proof}

\begin{lemma}
The set 
$$\mathcal{R}^2_{\Lambda,\varphi}=\{f\in C^1(S,\mathbb{R}):\forall (k_1,k_2)\in (\mathbb{Z}\times\mathbb{Z})\setminus \triangle,\ D(f\circ\varphi^{k_1}-f\circ\varphi^{k_2})_q(e^{s,u}_q)\neq 0 \}$$
is residual.    
\end{lemma}

\begin{proof}
Given $(k_1,k_2)\in (\mathbb{Z}\times\mathbb{Z})\setminus \triangle$, the set 
$$\mathcal{R}_{k_1,k_2}=\{f\in C^1(S,\mathbb{R}):\ D(f\circ\varphi^{k_1}-f\circ\varphi^{k_2})_q(e^{s,u}_q)\neq 0 \}$$
is open and dense. It is clearly open. On the other hand, as $\varphi^{k_1}(q)\neq \varphi^{k_2}(q)$, we can find a bump function $\lambda_{\varphi^{k_1}(q)}$ such that $\textit{supp}\ \lambda_{\varphi^{k_1}(q)}\subset W_{\varphi^{k_1}(q)}$ and $\varphi^{k_1}(q)\in \lambda_{\varphi^{k_1}(x)}^{-1}(\{1\})$, where $W_{\varphi^{k_1}(q)}$ is a neighborhood of $\varphi^{k_1}(q)$ which does not contain $\varphi^{k_2}(q)$. Given $f\in C^1(S,\mathbb{R})$ and $(v_s,v_u)\in \mathbb{R}^2$ of small norm, define 
$\tilde{f}=f+(v_s\cdot x_s+v_u\cdot x_u)\cdot \lambda_{\varphi^{k_1}(q)}$ where $(x_s,x_u)$ are the coordinates of the stable and unstable foliations for $\Lambda$ close to $\varphi^{k_1}(q)$ (we will compute the derivatives with respect to the same coordinates but at $q$). Under these conditions, $\tilde{f}$ is $C^1$-close to $f$ and
$$D(\tilde{f}\circ\varphi^{k_1}-\tilde{f}\circ\varphi^{k_2})_q(e^{s,u}_q)=v_{s,u}\cdot c_{s,u}+ D(f\circ\varphi^{k_1}-f\circ\varphi^{k_2})_q(e^{s,u}_q),$$
where $c_{s,u}\neq 0$ do not depend on $(v_s,v_u)$ and hence, for suitably chosen $(v_s,v_u)$, $D(\tilde{f}\circ\varphi^{k_1}-\tilde{f}\circ\varphi^{k_2})_q(e^{s,u}_q)\neq 0$. This shows that $\mathcal{R}_{k_1,k_2}$ is dense.

Finally, note that 
$$\mathcal{R}^2_{\Lambda,\varphi}=\bigcap\limits_{(k_1,k_2)\in (\mathbb{Z}\times\mathbb{Z})\setminus \triangle} \mathcal{R}_{k_1,k_2}.$$
\end{proof}

\begin{lemma}\label{noninjective}
    There exists an open and dense set $\mathcal{R}^3_{\Lambda,\varphi}\subset C^1(S,\mathbb{R})$ such that for $f\in \mathcal{R}^3_{\Lambda,\varphi}$, $f|_{\Lambda}$ is not injective.
\end{lemma}

\begin{proof}
By Theorem 1 of \cite{MR2}, the set 
$$\mathcal{R}^3_{\Lambda,\varphi}=\{f\in C^1(S,\mathbb{R}): \abs{M_{\Lambda, f}}=1\ \text{and if}\ z\in M_{\Lambda, f},\ Df_z(e^{s,u}_z)\neq 0  \}$$
is $C^1$-open and dense, where $M_{\Lambda, f}= \{x\in \Lambda: \forall y\in \Lambda \mbox{ , } f(x) \geq f(y) \}$. Thus, given $f\in \mathcal{R}^3_{\Lambda,\varphi}$, as $\varphi\in \mathcal{U}^{*}$, one has $(g_u,g_s)\in V$ and then by Theorem \ref{estable1}, one concludes that there is a non-trivial interval $I\subset f(\Lambda)$. If $f|_{\Lambda}$ were injective then, as $\Lambda$ is compact, $f|_{\Lambda}$ would be a homeomorphism. But this is a contradiction because in that case, $f^{-1}(I)\subset \Lambda$ would be a non-trivial connected subset of the totally disconnected space $\Lambda$. 
\end{proof}

\begin{lemma}\label{R4}
   The set $\mathcal{R}^4_{\Lambda,\varphi}$ of the functions $f\in C^1(S,\mathbb{R})$ for which there are $k_1,k_2\in \mathbb{Z}$ with $k_1\neq k_2$, a neighborhood $W_q$ of $q$ without periodic points of $\Lambda$ with period dividing $|k_1-k_2|$ and such that $0\in I$ where $I$ is an $(f\circ\varphi^{k_1}-f\circ\varphi^{k_2},W_q)$-interval and $D(f\circ\varphi^{k_1}-f\circ\varphi^{k_2})_q(e^{s,u}_q)\neq 0$, is open and dense.
\end{lemma}
\begin{proof}
  The set $\mathcal{R}^2_{\Lambda,\varphi}\cap \mathcal{R}^3_{\Lambda,\varphi}$ is residual and, $C^1(S,\mathbb{R})$ being a Baire space, it is also dense. Thus, to see the density of $\mathcal{R}^4_{\Lambda,\varphi}$, it suffices to approximate functions in the set $\mathcal{R}^2_{\Lambda,\varphi}\cap \mathcal{R}^3_{\Lambda,\varphi}$. Consider $x_1,x_2\in \Lambda$ such that $f(x_1)=f(x_2)$ and $x_1\neq x_2$. Given $\epsilon>0$, consider a bump function $\lambda_{x_2}$ with $x_1\notin \textit{supp}\ \lambda_{x_2}$ and $\delta_1>0$ small such that for $\eta$ with $|\eta|<\delta_1$, $\eta\cdot \lambda_{x_2}$ is $\epsilon$-close to the constant function with value $0$. Let $k_1,k_2\in \mathbb{Z}$ be such that $\varphi^{k_1}(q)\notin \textit{supp}\ \lambda_{x_2}$, $\varphi^{k_2}(q)\in \textit{int}\ (\lambda_{x_2}^{-1}(\{1\}))$, $d(\varphi^{k_1}(q),x_1)<\delta_2$ and $d(\varphi^{k_2}(q),x_2)<\delta_2$ where $\delta_2>0$ is such that $|f(\varphi^i(x))-f(\varphi^i(y))|<\frac{\delta_1}{4}$, for $i=0,k_1,k_2$, whenever $d(x,y)<\delta_2$.
   Consider a neighborhood $W_q$ of $q$ with $\textit{diam}(\varphi^i(W_q))<\delta_2$ for $i=0,k_1,k_2$ and such that $\varphi^{k_1}(W_q)\cap \textit{supp}\ \lambda_{x_2}=\emptyset$, $\varphi^{k_2}(W_q)\subset \lambda_{x_2}^{-1}(\{1\})$ and without periodic points of $\Lambda$ with period dividing $|k_1-k_2|$. As $\varphi\in \mathcal{U}^{*}$, one has $(g_u,g_s)\in V$, and then by Theorem \ref{estable1} there is 
   an $(f\circ\varphi^{k_1}-f\circ\varphi^{k_2},W_q)$-interval $I$. Furthermore, for each $x\in W_q$ we have
\begin{eqnarray*}
    |f(\varphi^{k_1}(x))-f(\varphi^{k_2}(x))|&\leq& |f(\varphi^{k_1}(x))-f(\varphi^{k_1}(q))|+|f(\varphi^{k_1}(q))-f(x_1)|+\\&&|f(x_2)-f(\varphi^{k_2}(q))|+|f(\varphi^{k_2}(q))-f(\varphi^{k_2}(x))|\\ &<& \frac{\delta_1}{4}+\frac{\delta_1}{4}+\frac{\delta_1}{4}+\frac{\delta_1}{4}=\delta_1.
\end{eqnarray*}
Thus, if $c\in I$ then $|c|<\delta_1$. Fix some $c\in I$ and take $\tilde{f}=f+c\cdot \lambda_{x_2}$. Then $\tilde{f}$ is $\epsilon$-close to $f$ and, since for each $x\in W_q$
$$(\tilde{f}\circ\varphi^{k_1}-\tilde{f}\circ\varphi^{k_2})(x)=f(\varphi^{k_1}(x))-f(\varphi^{k_2}(x))-c,$$
we have that, if $h|_{W_q}$ is $C^1$-close to $(\tilde{f}\circ\varphi^{k_1}-\tilde{f}\circ\varphi^{k_2})|_{W_q}$, then $h|_{W_q}+c$ is $C^1$-close to   $(f\circ\varphi^{k_1}-f\circ\varphi^{k_2})|_{W_q}$ and hence $I\subset (h+c)(W_q\cap \Lambda)$, or equivalently, $I-c\subset h(W_q\cap \Lambda)$. We conclude that $I-c$ is an $(\tilde{f}\circ\varphi^{k_1}-\tilde{f}\circ\varphi^{k_2},W_q)$-interval with $0\in I-c$. 

If $f\in \mathcal{R}^4_{\Lambda,\varphi}$ and $\tilde{f}$ is close to $f$ then $D(\tilde{f}\circ\varphi^{k_1}-\tilde{f}\circ\varphi^{k_2})_q(e^{s,u}_q)\neq 0$ and $(\tilde{f}\circ\varphi^{k_1}-\tilde{f}\circ\varphi^{k_2})|_{W_q}$ is close to $(f\circ\varphi^{k_1}-f\circ\varphi^{k_2})|_{W_q}$. Thus, by definition and Remark \ref{remarkestable1}, the same neighborhood $W_q$ of $q$, interval $I$ and $k_1,k_2\in \mathbb{Z}$ work for $\tilde{f}$. Then $\mathcal{R}^4_{\Lambda,\varphi}$ is open.
\end{proof}

\begin{theorem}\label{noG(2)}
  There exists a residual set $\widetilde{\mathcal{R}}_{\Lambda,\varphi}\subset C^1(S,\mathbb{R})$ such that for $f\in \widetilde{\mathcal{R}}_{\Lambda,\varphi}$, $(\Lambda,\varphi,f)$ does not satisfy the property $G(2)$.
\end{theorem}

\begin{proof}
    Define $\widetilde{\mathcal{R}}_{\Lambda,\varphi}=\mathcal{R}^1_{\Lambda,\varphi}\cap \mathcal{R}^4_{\Lambda,\varphi}$ where $\mathcal{R}^1_{\Lambda,\varphi}$ and $\mathcal{R}^4_{\Lambda,\varphi}$ are given in Lemmas \ref{R1} and \ref{R4}, respectively. Given $f\in \widetilde{\mathcal{R}}_{\Lambda,\varphi}$, by Lemma \ref{R4}, there are $k_1,k_2\in \mathbb{Z}$ with $k_1\neq k_2$, a neighborhood $W_q$ of $q$ without periodic points of $\Lambda$ with period dividing $|k_1-k_2|$ and $x\in W_q$ with $f(\varphi^{k_1}(x))=f(\varphi^{k_2}(x))$. We claim that $x\notin \textit{Per}(\varphi)$ because otherwise the period of $\varphi^{k_1}(x)$ (equal to the period of $x$) does not divide $|k_1-k_2|$ and then 
    by Lemma \ref{R1}
    $$f(\varphi^{k_1}(x))\neq f(\varphi^{k_2-k_1}(\varphi^{k_1}(x)))=f(\varphi^{k_2}(x))$$ 
     which is absurd.
\end{proof}

\begin{corollary}
There exists a residual set $\mathcal{R}_{\Lambda,\varphi}\subset C^1(S,\mathbb{R})$ such that for $f\in\mathcal{R}_{\Lambda,\varphi}$, $(\Lambda,\varphi,f)$ satisfies the property $G^*(3)$. 
\end{corollary}
\begin{proof}
Intersect the residual sets given in Theorems \ref{Gn+1general} and \ref{noG(2)}.
\end{proof}

\section{Improving Theorem \ref{noG(2)}}

In this section, we will prove that the set $\widetilde{\mathcal{R}}_{\Lambda,\varphi}$ in Theorem \ref{noG(2)} can be taken to be open and dense. To do this, we will prove a finer version of Theorem \ref{estable1}.

\subsection{Renormalization operators and dimension of the fiber of points in the image of horseshoes by real functions}

Following \cite{MY}, let $(\mathcal{A},\mathcal{B},\Sigma_{\mathcal{B}},g)$ define a regular Cantor set $K$. The different $k^{\underline{\theta}}$, where $\underline{\theta} \in \Sigma_{\mathcal{B}}^-$, are related in the following way: let
$F^{\underline{\theta}}$ be the affine map from $I(\theta_0)$ onto $k^{\bar{\sigma}(\underline{\theta})}(I(\theta_{-1},\theta_0))$ with the same orientation as $f_{\theta_{-1},\theta_0}$, where $\bar{\sigma}$ is the shift map. Then, on $I(\theta_0)$:
$$F^{\underline{\theta}} \circ k^{\underline{\theta}} = k^{\bar{\sigma}(\underline{\theta})} \circ f_{\theta_{-1},\theta_0}.
$$
Given $(\underline{\theta},A)\in \mathbb{A}$ and $\theta_1\in \mathcal{A}$ with $(\theta_0,\theta_1) \in \mathcal{B}$, we define the renormalization operator $T_{\theta_1,\theta_0}$ as
$$ T_{\theta_1,\theta_0}(\underline{\theta},A) = (\underline{\theta}\theta_1, A \circ F^{\underline{\theta}\theta_1}).$$
The definition can be extended to finite admissible words by composition.

Given $\tilde{d}>0$, we say that a compact subset $\mathcal{L}\subset \mathcal{C}$ is  $\tilde{d}$-recurrent if the following holds: for any $((\underline{\theta},A),(\underline{\theta}',A'))$ representing a point $u\in \mathcal{L}$, we can find pairs $(\underline{a}^1,\underline{a'}^1),\dots, (\underline{a}^k,\underline{a'}^k)$ of words such that 

\begin{itemize}
    \item the first letter of $\underline{a}^i$ (resp. $\underline{a'}^i$) is $\theta_0$ (resp. $\theta'_0$);
    \item the intervals $I(\underline{a}^i)$ are disjoint;
    \item $(T_{\underline{a}^i}(\underline{\theta},A),T_{\underline{a'}^i}'(\underline{\theta}',A'))$ represents a point in $\textit{int}\ \mathcal{L}$ for $1\leq i \leq k;$
    \item $\sum\limits_{i=1}^k |k^{\underline{\theta}}(I(\underline{a}^i))|^{\tilde{d}} > 1.$
\end{itemize}
The property of being $\tilde{d}$-recurrent is an open condition on $(g, g')$.
\begin{theorem}
   If $HD(K) + HD(K') > 1$ and $0 < \tilde{d} < HD(K) + HD(K')-1$ then we can find, arbitrarily close to $g$, $g'$ (in the $C^\infty$-topology), perturbations $\tilde{g}$, $\tilde{g}'$ having a non-empty $\tilde{d}$-recurrent compact set of relative configurations. 
\end{theorem}
Assume that we are given another set of data $(\mathcal{A}',\mathcal{B}',\Sigma_{\mathcal{B}'}, g')$ defining the regular Cantor set $K'$. Given $\tilde{d}>0$, we say that a smooth configuration $(h,h')\in \mathcal{P}(a)\times \mathcal{P} '(a')$ for $K\cap I(a)$, $K'\cap I(a')$ is
\begin{itemize}
\item \textit{$\tilde{d}$-intersecting} if the Hausdorff dimension of  $h(K\cap I(\underline{a})) \cap h'(K'\cap I(\underline{a}'))$ is greater than $\tilde{d}$;
\item \textit{$\tilde{d}$-stably intersecting} if it is still $\tilde{d}$-intersecting when we perturb $(h,h')\in\mathcal{P}\times\mathcal{P}'$ and $(g,g')$ in $\Omega_{\Sigma_{\mathcal{B}}} \times \Omega_{\Sigma_{\mathcal{B}'}}$. 
\end{itemize}
As before, we can extend these definitions to the level of $\mathbb{A}\times{\mathbb{A}}'$ or $\mathcal{C}$.

We consider the following subset $V_{\tilde{d}}$ of $\Omega_{\Sigma_{\mathcal{B}}} \times \Omega_{\Sigma_{\mathcal{B}'}}$. A pair $(g, g')$ belongs to $V_{\tilde{d}}$ if for any $[(\underline{\theta},A), (\underline{\theta}',A')] \in \mathbb{A} \times {\mathbb{A}}'$ there is a translation $R_t$ ($t$ in $\mathbb{R}$) such that $(R_t\circ A \circ k^{\underline{\theta}}, A'\circ k^{\prime\underline{\theta}'})$ is a $\tilde{d}$-stably intersecting configuration.

\begin{proposition}
The set $V_{\tilde{d}}$ is open in $\Omega_{\Sigma_{\mathcal{B}}}\times\Omega_{\Sigma_{\mathcal{B}'}}$, and $V_{\tilde{d}} \cap (\Omega_{\Sigma_{\mathcal{B}}}^\infty \times \Omega_{\Sigma_{\mathcal{B}'}}^\infty)$ is dense (for the $C^\infty$-topology) in the set $\{(g,g')\in \Omega_{\Sigma_{\mathcal{B}}}\times\Omega_{\Sigma_{\mathcal{B}'}} : HD(K) + HD(K') > 1\}$. 
\end{proposition}

\begin{proof}
Let us first prove that $V_{\tilde{d}}$ is open. For $\lambda \in \mathbb{R}^*$, denote by $H_\lambda$ the homothety $x \mapsto \lambda x$. Let $(g,g') \in \Omega_{\Sigma_{\mathcal{B}}} \times \Omega_{\Sigma_{\mathcal{B}'}}$, and $R > 1$ be larger than the supremum of the derivatives of the expansive maps $g$, $g'$. Then $(g, g')$ belongs to $V_{\tilde{d}}$ if and only if for every $\underline{\theta} \in \Sigma_{\mathcal{B}}^-$, $\underline{\theta}'\in \Sigma_{\mathcal{B}'}^{-}$, $\lambda \in J_R = [-R, -R^{-1}] \cup [R^{-1}, R]$, there exists $t \in \mathbb{R}$ such that $(R_t\circ k^{\underline{\theta}}, H_\lambda \circ k^{\underline{\theta}'})$ is a $\tilde{d}$-stably intersecting configuration.

Using the compactness of the set of $(\underline{\theta}, \underline{\theta}',\lambda)$ under consideration, we see not only that $V_{\tilde{d}}$ is open, but also that for $(g,g') \in V_{\tilde{d}}$ the following is true: there exist $\delta > 0$, a neighborhood $W$ of $(g,g')$ in $\Omega_{\Sigma_{\mathcal{B}}}\times\Omega_{\Sigma_{\mathcal{B}'}}$ and a neighborhood $Z$ of the identity in $\bigcup_{r > 1} \textit{Diff}^r(\mathbb{R})$ such that for any $(\underline{\theta}, \underline{\theta}',\lambda) \in \Sigma_{\mathcal{B}}^- \times \Sigma_{\mathcal{B}'}^{-}\times J_R$ there is an interval $J$ of length $\delta$ with $(R_t\circ\tilde h\circ k^{\underline{\theta}}, \tilde h'\circ k^{\underline{\theta}'})$ being a stably intersecting configuration for all $t \in J$,\,\, $\tilde h, \tilde h'\in Z$ and $(\tilde g, \tilde g') \in W$.

To show the density of $V_{\tilde{d}}$, we will show that if $(g,g')$ admits a non-empty $\tilde{d}$-recurrent compact set $\mathcal{L}$ (meeting both orientations if $g$ and $g'$ are orientation-preserving), and if there are periodic points $x$, $x'$ of period $n$, $n'$ of $g$, $g'$, respectively, such that
$$
\frac{\log |Dg^n(x)|}{\log |Dg^{\prime n'}(x')|}
$$
is irrational, then $(g,g') \in V_{\tilde{d}}$. Indeed, let $\underline{a}$ (resp. $\underline{a}')$ be the word in $\Sigma_{\mathcal{B}}$ (resp. $\Sigma_{\mathcal{B}'}^{-})$ of length $n+1$ (resp. $n'+1$) such that $f_{\underline{a}}(x) = x$ (resp. $f_{\underline{a}'}'(x') = x')$. Let $N$ be the set of $(\underline{\theta}, \underline{\theta}',\lambda) \in \Sigma_{\mathcal{B}}^- \times \Sigma_{\mathcal{B}'}^{-} \times \mathbb{R}^*$ such that there exists $t \in \mathbb{R}$ for which $(R_t \circ k^{\underline{\theta}}, H_\lambda \circ k^{\underline{\theta}'})$ have $\tilde{d}$-stable intersection.

From the existence of the compact $\tilde{d}$-recurrent set $\mathcal{L}$, we deduce that $N$ is non-empty, and even that for any given $(\underline{\theta}, \underline{\theta'}) \in \Sigma_{\mathcal{B}}^- \times \Sigma_{\mathcal{B}'}^{-}$ there are $\lambda_1 < 0 < \lambda_2$ such that $(\underline{\theta}, \underline{\theta'}, \lambda_i) \in N$ for $i=1,2$. But then, setting $\underline{\bar {a}} = (\dots\underline{a}, \underline{a}, \underline{a})$ and $\underline{\bar {a}}' = (\dots \underline{a}', \underline{a}', \underline{a}')$, the hypothesis on the eigenvalues implies that $(\underline{\bar {a}}, \underline{\bar {a}}',\lambda) \in N$ for all $\lambda \in \mathbb{R}^*$. Using the renormalization operators again, we finally get that $N = \Sigma_{\mathcal{B}}^- \times \Sigma_{\mathcal{B}'}^{-} \times \mathbb{R}^*$. The proof is complete. 
\end{proof}

\begin{definition}
Let $K$, $K'$ be two regular Cantor sets with $HD(K)+HD(K')>1$ and $0<\tilde{d}<HD(K)+HD(K')-1$. Given an open set $W\subset \mathbb{R}^2$ with $W\cap (K\times K')\neq \emptyset$, we say that a non-trivial interval $I\subset \mathbb{R}$ is an $(f,W,\tilde{d})$-interval for a $C^{1}$-function $f \colon U \to \mathbb{R}$, where $W\subset U$, if, given $t\in I$, one has $HD(\tilde{f}|_{W\cap (K\times K')}^{-1}(\{t\}))>\tilde{d}$ whenever $\tilde{f}|_{W}$ is $C^{1}$-close to $f|_W$. 
\end{definition}

\begin{remark}\label{remarkestable2}
    It follows from the definition that if $I\subset \mathbb{R}$ is an $(f,W,\tilde{d})$-interval then it is also an $(\tilde{f},W,\tilde{d})$-interval if $\tilde{f}|_W$ is $C^{1}$-close to $f|_W$. 
\end{remark}

\begin{theorem}\label{estable2}
Let $K$, $K'$ be two regular Cantor sets with expanding maps $g$, $g'$. Suppose that $HD(K)+HD(K')>1$ and $(g,g')\in V_{\tilde{d}}$, where $0<\tilde{d}<HD(K)+HD(K')-1$. Let $f$ be a $C^{1}$-function $f \colon U \to \mathbb{R}$ with $K\times K'\subset U\subset {\mathbb{R}}^{2}$ such that, at some point $(x_1,x_2)\in K\times K'$, its gradient is not parallel to either of the two coordinate axes. Then, given a neighborhood $W\subset U$ of $(x_1,x_2)\in K\times K'$, there exists an $(f, W, \tilde{d})$-interval.
\end{theorem}

\begin{proof}
By hypothesis and by continuity of $\nabla f$, we can find  a pair of periodic points $p_{1}$, $p_{2}$ of $K$ and $K'$, respectively, with addresses ${\overline{\underline{a}}}_{1}=\underline{a}_{1}\underline{a}_{1}\underline{a}_{1}...$ and $\overline{\underline{a}}_{2}=\underline{a}_{2}\underline{a}_{2}\underline{a}_{2}...$, where $\underline{a}_{1}=((\underline{a}_{1})_0,\dots,(\underline{a}_{1})_l)$ and $\underline{a}_{2}=((\underline{a}_{2})_0,\dots,(\underline{a}_{2})_m)$ are finite sequences, such that  $(p_1,p_2)\in W$ and  $\nabla f(p_{1},p_{2})$ has both coordinates different from $0$. There are increasing sequences of natural numbers $(m_k)$, $(n_k)$ such that the intervals $I(\underline{a}^{m_k}_1)$ and $I(\underline{a}^{n_k}_2)$ defined by the finite words ${\underline{a}^{m_k}_1}$ and ${\underline{a}^{n_k}_2}$, satisfy 
$$\frac{|I(\underline{a}^{m_k}_1)|}{|I(\underline{a}^{n_k}_2)|}\in (C^{-1},C) \ \text{for some} \ C>1.$$

Set $I((\underline{a}_{2})_m)=[a',b']$, $I((\underline{a}_{1})_l)=[a,b]$, $I(\underline{a}^{n_k}_2)=[a'_k,b'_k]$ and $I(\underline{a}^{m_k}_1)=[a_k,b_k]$. The affine maps $B(\underline{a}^{m_k}_1)\colon I(\underline{a}^{m_k}_1)\to I((\underline{a}_{1})_l)$ and $B(\underline{a}^{n_k}_2)\colon I(\underline{a}^{n_k}_2)\to I((\underline{a}_{2})_m)$ are given by 
$$B(\underline{a}^{m_k}_1)(x)=s(c_k)\frac{|I((\underline{a}_{1})_l)|}{|I(\underline{a}^{m_k}_1)|}(x-a_k)+c_k$$ 
where $c_k\in \{a,b\}$, $s(c_k)=+1$ if $c_k=a$, $s(c_k)=-1$ if $c_k=b$; and 
$$B(\underline{a}^{n_k}_2)(x)=s(c'_k)\frac{|I((\underline{a}_{2})_m)|}{|I(\underline{a}^{n_k}_2)|}(x-a'_k)+c'_k$$ 
where $c'_k\in \{a',b'\}$, $s(c'_k)=+1$ if $c'_k=a'$ and $s(c'_k)=-1$ if $c'_k=b'$.

Thus, after passing to a subsequence, we can assume that $c_k=c$, $c'_k=c'$ are constant sequences and   $\frac{|I(\underline{a}^{m_k}_1)|}{|I(\underline{a}^{n_k}_2)|}\rightarrow \lambda \in [C^{-1},C]$ as $k\to \infty$. Define 

$$\tilde{\lambda}=-s(c)s(c')\frac{|I((\underline{a}_{2})_m)|}{|I((\underline{a}_{1})_l)|}\frac{\frac{\partial f}{\partial x}(p_1,p_2)}{\frac{\partial f}{\partial y}(p_1,p_2)}\lambda.$$ 

 As $(g,g')\in V_{\tilde{d}}$, there is $t\in \mathbb{R}$ such that $(\tilde{\lambda} (k^{{\overline{\underline{a}}}_{1}}-c)+t,k^{{\overline{\underline{a}}}_{2}})$ is a $\tilde{d}$-stably intersecting configuration. In particular, there are $\tilde{x}\in K\cap I(({\underline{a}_1})_l)$ and $\tilde{y}\in K'\cap I((\underline{a}_2)_m)$ such that $x_0=k^{{\overline{\underline{a}}}_{1}}(\tilde{x})$ and $y_0=k^{{\overline{\underline{a}}}_{2}}(\tilde{y})$ with $\tilde{\lambda} (x_0-c)+t=y_0$. Moreover, $\tilde{x}=g^{m_k|\underline{a}_1|-1}(\bar{x}_k)$ and $\tilde{y}=(g')^{n_k|\underline{a}_{2}|-1}(\bar{y}_k)$, for some $\bar{x}_k\in K\cap I(\underline{a}^{m_k}_1)$ and $\bar{y}_k\in K'\cap I(\underline{a}^{n_k}_2)$.

We can assume that  $\nabla \tilde{f}(p_1,p_2)$ has both coordinates different from $0$ for $\tilde{f}$ with $\tilde{f}|_{W}$ close to $f|_W$. Thus, the function $F_{\tilde{f}}(x,y)=(x,\tilde{f}(x,y))$ has Jacobian determinant different from $0$ at $(p_1,p_2)$. We conclude from the inverse function theorem that there exists a neighborhood $\tilde{W}$ of $(p_1,f(p_1,p_2))$ and a $C^{1}$-diffeomorphism $H_{\tilde{f}}$ defined in $\tilde{W}$ with $H_{\tilde{f}}(\tilde{W})\subset W$ and varying continuously with $\tilde{f}$ such that 
$$(x,y)=F_{\tilde{f}}(H_{\tilde{f}}(x,y))=(\pi_x(H_{\tilde{f}}(x,y)),\tilde{f}(H_{\tilde{f}}(x,y))).$$
In particular, $H_{\tilde{f}}(x,y)=(x,g^{\tilde{f}}(x,y))$ where $g^{\tilde{f}}=\pi_y\circ H_{\tilde{f}}$ and $\tilde{f}(H_{\tilde{f}}(x,y))=y$, so $\frac{\partial g^{\tilde{f}}}{\partial x}(x,y)=-\frac{\frac{\partial \tilde{f}}{\partial x}(H_{\tilde{f}}(x,y))}{\frac{\partial \tilde{f}}{\partial y}(H_{\tilde{f}}(x,y))}$. 

Taking $k$ large enough, we can assume that $H_{\tilde{f}}$ is defined in $F_{\tilde{f}}(I(\underline{a}^{m_k}_1)\times I(\underline{a}^{n_k}_2))$ and it is such that given $s\in \tilde{f}(I(\underline{a}^{m_k}_1)\times I(\underline{a}^{n_k}_2))$ and $x\in I(\underline{a}^{m_k}_1)$, we can find a $y$ with $(x,y)\in H_{\tilde{f}}(\tilde{W})$ and $\tilde{f}(x,y)=s$ (note that it is not always true that $y\in I(\underline{a}^{n_k}_2)$). Given $s\in \tilde{f}(I(\underline{a}^{m_k}_1)\times I(\underline{a}^{n_k}_2))$ put $g^{\tilde{f}}_{s}(x)=g^{\tilde{f}}(x,s)$. Then we have 
\begin{eqnarray*}
  g^{\tilde{f}}_s(x)=y&\longleftrightarrow& (x,g^{\tilde{f}}(x,s))=(x,y)\longleftrightarrow H_{\tilde{f}}(x,s)=(x,y)\\ &\longleftrightarrow&  F_{\tilde{f}}(x,y)=(x,s) \longleftrightarrow \tilde{f}(x,y)=s.  
\end{eqnarray*} 
So, given $s\in \tilde{f}(I(\underline{a}^{m_k}_1)\times I(\underline{a}^{n_k}_2))$, the function $\pi_y$ restricted to $\tilde{f}|_{(K\cap I(\underline{a}^{m_k}_1))\times (K'\cap I(\underline{a}^{n_k}_2))}^{-1}\\ (\{s\})$ is such that $\pi_y(x,y)=y=g^{\tilde{f}}_s(x)$. We conclude that $$g^{\tilde{f}}_{s}(K\cap I(\underline{a}^{m_k}_1))\cap  (K'\cap I(\underline{a}^{n_k}_2))\subset \pi_y(\tilde{f}|_{(K\cap I(\underline{a}^{m_k}_1))\times (K'\cap I(\underline{a}^{n_k}_2))}^{-1}(\{s\})).$$ 
Thus, $HD(g^{\tilde{f}}_{s}(K\cap I(\underline{a}^{m_k}_1))\cap  (K'\cap I(\underline{a}^{n_k}_2)))>\tilde{d}$ implies that 
$HD(\tilde{f}|_{(K\cap I(\underline{a}^{m_{k}}_1))\times (K'\cap I(\underline{a}^{n_k}_2))}^{-1}\\(\{s\}))>\tilde{d}$. Then, our problem reduces to proving that $HD(g^{\tilde{f}}_{s}(K\cap I(\underline{a}^{m_{k_0}}_1))\cap (K'\cap I(\underline{a}^{n_{k_0}}_2)))>\tilde{d}$, for $\tilde{f}$ with $\tilde{f}|_{W}$ close to $f|_W$ and $s$ close to $f(\bar{x}_{k_0},\bar{y}_{k_0})$, where $k_0$ is large and fixed, since in that case, as $F_{\tilde{f}}(I(\underline{a}^{m_{k_0}}_1)\times I(\underline{a}^{n_{k_0}}_2))\subset \tilde{W}$, one has $I(\underline{a}^{m_{k_0}}_1)\times I(\underline{a}^{n_{k_0}}_2)\subset H_{\tilde{f}}(\tilde{W})\subset W$, and hence 
$$HD(\tilde{f}|_{W\cap (K\times K')}^{-1}(\{s\}))\geq HD(\tilde{f}|_{(K\cap I(\underline{a}^{m_{k_0}}_1))\times (K'\cap I(\underline{a}^{n_{k_0}}_2))}^{-1}(\{s\}))>\tilde{d}.$$

Given $k$, let $s_k=f(\bar{x}_{k},\bar{y}_{k})$ and let us prove that $\mathscr{B}(\underline{a}^{n_k}_2)\circ g^f_{s_k}\circ B(\underline{a}^{m_k}_1)^{-1}$ converges to $\tilde{\lambda}(x-c)+t$ in the $C^{1}$-topology, where $\mathscr{B}(\underline{a}^{n_k}_2)$ is the natural extension of $B(\underline{a}^{n_k}_2)$ to $\mathbb{R}$.
In fact, if $\epsilon'=|I((\underline{a}_{2})_m)|$, $\epsilon=|I((\underline{a}_{1})_l)|$, $\epsilon'_k=|I(\underline{a}^{n_k}_2)|$ and $\epsilon_k=|I(\underline{a}^{m_k}_1)|$, one has:
\begin{eqnarray}\label{ET}
\nonumber &&(\mathscr{B}(\underline{a}^{n_k}_2)\circ g^f_{s_k}\circ B(\underline{a}^{m_k}_1)^{-1})(x)\\ &=&s(c')\frac{\epsilon'}{\epsilon'_k}(g^f_{s_k}(s(c)\frac{\epsilon_k}{\epsilon}(x-c)+a_k)-a'_k)+c'
\nonumber\\ 
&=&s(c')\frac{\epsilon'}{\epsilon'_k}\left(  g^f_{s_{k}}(a_k)+(g^f_{s_{k}})'(a_k)s(c)\frac{\epsilon_k}{\epsilon}(x-c)+r(s(c)\frac{\epsilon_k}{\epsilon}(x-c))-a'_{k}\right)+c' \nonumber \\
&=& \mathscr{B}(\underline{a}^{n_k}_2)(g^f_{s_k}(a_k))+(g^f_{s_{k}})'(a_k)s(c)s(c')\frac{\epsilon'}{\epsilon}\frac{\epsilon_k}{\epsilon'_k}(x-c)+s(c')\frac{\epsilon'}{\epsilon'_k}r(s(c)\frac{\epsilon_k}{\epsilon}(x-c)).
\end{eqnarray}
Since $g^f_{s_k}(\bar{x}_{k})=\bar{y}_{k}$, $\mathscr{B}(\underline{a}^{n_k}_2)(g^f_{s_k}(\bar{x}_{k}))=B(\underline{a}^{n_k}_2)(\bar{y}_{k})=B(\underline{a}^{n_k}_2)(f_{\underline{a}^{n_k}_2}(\tilde{y}))$ and the definition of limit geometries implies that $\mathscr{B}(\underline{a}^{n_k}_2)(g^f_{s_k}(\bar{x}_{k}))$ converges to $k^{{\overline{\underline{a}}}_{2}}(\tilde{y})=y_0=\tilde{\lambda}(x_0-c)+t$, and also $B(\underline{a}^{m_k}_1)(\bar{x}_{k})=B(\underline{a}^{m_k}_1)(f_{\underline{a}^{m_k}_1}(\tilde{x}))$ converges to $k^{{\overline{\underline{a}}}_{1}}(\tilde{x})=x_0$. Therefore, by equation (\ref{ET})
\begin{eqnarray}\label{ETT}
\nonumber &&(\mathscr{B}(\underline{a}^{n_k}_2)\circ g^f_{s_k})(\bar{x}_{k_0})\nonumber\\ 
&=&(\mathscr{B}(\underline{a}^{n_k}_2)\circ g^f_{s_k}\circ B(\underline{a}^{m_k}_1)^{-1})(B(\underline{a}^{m_k}_1)(\bar{x}_{k_0}))
\nonumber\\ 
&=&\mathscr{B}(\underline{a}^{n_k}_2)(g^f_{s_k}(a_k))+(g^f_{s_{k}})'(a_k)s(c)s(c')\frac{\epsilon'}{\epsilon}\frac{\epsilon_k}{\epsilon'_k}(B(\underline{a}^{m_k}_1)(\bar{x}_{k_0})-c)+\nonumber \\&&s(c')\frac{\epsilon'}{\epsilon'_k}r(s(c)\frac{\epsilon_k}{\epsilon}(B(\underline{a}^{m_k}_1)(\bar{x}_{k_0})-c)).
\end{eqnarray}
Note that 
$$(g^f_{s_{k}})'(x)=\frac{\partial g^{f}}{\partial x}(x,f(\bar{x}_{k},\bar{y}_{k}))=-\frac{\frac{\partial f}{\partial x}(H_{f}(x,f(\bar{x}_{k},\bar{y}_{k})))}{\frac{\partial f}{\partial y}(H_{f}(x,f(\bar{x}_{k},\bar{y}_{k})))},$$ 
and that $a_k, \bar{x}_{k}, B(\underline{a}^{m_k}_1)^{-1}(x)\to p_1$, $\bar{y}_{k}\to p_2$ as $k\to +\infty$.

So, if $k\to +\infty$, then the left-hand side of the equality (\ref{ETT}) converges to  $\tilde{\lambda}(x_0-c)+t$, and since
$(g^f_{s_{k}})'(a_k)\to -\frac{\frac{\partial f}{\partial x}(p_1,p_2)}{\frac{\partial f}{\partial y}(p_1,p_2)}$, $\frac{\epsilon_k}{\epsilon'_{k}}\to \lambda$, $B(\underline{a}^{m_k}_1)(\bar{x}_{k_0})\to x_{0}$ and $\frac{r(s(c)\frac{\epsilon_k}{\epsilon}(B(\underline{a}^{m_k}_1)(\bar{x}_{k})-c))}{\epsilon_k}\to 0$, by definition of $\tilde{\lambda}$ and (\ref{ETT}) we have that 
\begin{equation}\label{ET2,2}
\mathscr{B}(\underline{a}^{n_k}_2)(g^f_{s_k}(a_k))\to \tilde{\lambda}(x_0-c)+t-\tilde{\lambda}(x_0-c)=t.
\end{equation}
Thus, by (\ref{ET}) and (\ref{ET2,2}) we have 
$$\lim_{k\to +\infty}(\mathscr{B}(\underline{a}^{n_k}_2)\circ g^f_{s_k}\circ B(\underline{a}^{m_k}_1)^{-1})(x)=\tilde{\lambda}(x-c)+t$$
Moreover, since $g^f_{s_{k}}$ is a $C^{1}$-function,
$$(\mathscr{B}(\underline{a}^{n_k}_2)\circ g^f_{s_k}\circ B(\underline{a}^{m_k}_1)^{-1})'(x)=s(c')\frac{\epsilon'}{\epsilon_{k}'}(g^f_{s_{k}})'(B(\underline{a}^{m_k}_1)^{-1}(x))s(c)\frac{\epsilon_k}{\epsilon} \to  \tilde{\lambda}.$$
This concludes the proof of the claim.

Therefore,
$$\mathscr{B}(\underline{a}^{n_k}_2)\circ g^f_{s_k}\circ f_{\underline{a}^{m_k}_1}=(\mathscr{B}(\underline{a}^{n_k}_2)\circ g^f_{s_k}\circ B(\underline{a}^{m_k}_1)^{-1})\circ (B(\underline{a}^{m_k}_1)\circ f_{\underline{a}^{m_k}_1})\to \tilde{\lambda}(k^{{\overline{\underline{a}}}_1}-c)+t.$$

As $B(\underline{a}^{n_k}_2)\circ f_{\underline{a}^{n_k}_2}\to k^{{\overline{\underline{a}}}_2}$ and $(\tilde{\lambda}(k^{{\overline{\underline{a}}}_{1}}-c)+t,k^{{\overline{\underline{a}}}_{2}})$ is a $\tilde{d}$-stably intersecting configuration, and $g^{\tilde{f}}_s$ is $C^{1}$-close to $g^f_{s_k}$ for $\tilde{f}$ with $\tilde{f}|_{W}$ close to $f|_W$ and $s$ close to $s_k$, for $k_0$ large enough we have that $(\mathscr{B}(\underline{a}^{n_{k_0}}_2)\circ g^{\tilde{f}}_s\circ f_{\underline{a}^{m_{k_0}}_1},B(\underline{a}^{n_{k_0}}_2)\circ f_{\underline{a}^{n_{k_0}}_2})$ is a $\tilde{d}$-intersecting configuration if $\tilde{f}|_{W}$ is close to $f|_W$ and $s$ is close to $s_{k_0}$, or, in other words,
$$HD(\mathscr{B}(\underline{a}^{n_{k_0}}_2)(g^{\tilde{f}}_{s}(K\cap I(\underline{a}^{m_{k_0}}_1)))\cap B(\underline{a}^{n_{k_0}}_2)(K'\cap I(\underline{a}^{n_{k_0}}_2)))>\tilde{d}.$$
As $\mathscr{B}(\underline{a}^{n_{k_0}}_2)$ is a diffeomorphism, one has that
$$HD(g^{\tilde{f}}_{s}(K\cap I(\underline{a}^{m_{k_0}}_1))\cap (K'\cap I(\underline{a}^{n_{k_0}}_2)))>\tilde{d},$$
as we wished to show.
\end{proof}
As before, let $\varphi_0$ be a smooth diffeomorphism of a surface $S$ having a horseshoe $\Lambda_0$ and $\mathcal{U}$ a $C^{\infty}$-neighborhood of $\varphi_0$ in the space $\textrm{Diff}^{\infty}(S)$ of smooth diffeomorphisms of $S$ such that $\Lambda_0$ admits a continuation $\Lambda$ for every $\varphi\in\mathcal{U}$. We have the following result from \cite{MY-10}:

\begin{theorem}\label{gugu2}
Suppose that the sum of the Hausdorff dimensions of the regular Cantor sets $K^u$ and $K^s$ defined by $g_u$ and $g_s$ is greater than $1$. Then, if the neighborhood $\mathcal{U}$ of $\varphi_{0}$ in $\textit{Diff}\ ^{\infty}(S)$ is sufficiently small, there is an open and dense set $\mathcal{U}^{*}\subset \mathcal{U}$ such that for $\varphi \in \mathcal{U}^{*}$ the corresponding pair of expanding maps $(g_u,g_s)$ belongs to $V_{\tilde{d}}$, as long as $0 < \tilde{d} < HD(K^s) + HD(K^u)-1$ for $\varphi\in\mathcal{U}$.
\end{theorem}

\subsection{Proof of the improvement of Theorem \ref{noG(2)}}

Take a smooth diffeomorphism $\varphi_0:S\rightarrow S$ of a surface $S$, having a horseshoe $\Lambda_0$. Consider $\mathcal{U}^{*}$ and $\tilde{d}>0$ as given in Theorem \ref{gugu2}. Fix some $\varphi\in \mathcal{U}^{*}$ and $q\in \Lambda$ with $\overline{\mathcal{O}(q)}=\Lambda$. 

\begin{lemma}\label{Ropen}
   The set $\widetilde{\mathcal{R}}_{\Lambda,\varphi}$ of the functions $f\in C^1(S,\mathbb{R})$ for which there are $k_1,k_2\in \mathbb{Z}$ with $k_1\neq k_2$, a neighborhood $W_q$ of $q$ such that $0\in I$ where $I$ is an $(f\circ\varphi^{k_1}-f\circ\varphi^{k_2},W_q,\tilde{d})$-interval and $D(f\circ\varphi^{k_1}-f\circ\varphi^{k_2})_q(e^{s,u}_q)\neq 0$, is open and dense.
\end{lemma}
\begin{proof}
 The proof is essentially the same as that for Lemma \ref{R4}. However, in this case, we do not need to take the neighborhood $W_q$ of $q$ without periodic points of period dividing $|k_1-k_2|$, and we have to assume that the interval $I$ with $0\in I$ is an $(f\circ\varphi^{k_1}-f\circ\varphi^{k_2},W_q,\tilde{d})$-interval instead of an $(f\circ\varphi^{k_1}-f\circ\varphi^{k_2},W_q)$-interval. We conclude the result using Theorem \ref{estable2} and Remark \ref{remarkestable2} in this case.
\end{proof}

\begin{theorem}
  There exists an open and dense set $\widetilde{\mathcal{R}}_{\Lambda,\varphi}\subset C^1(S,\mathbb{R})$ such that for $f\in \widetilde{\mathcal{R}}_{\Lambda,\varphi}$, $(\Lambda,\varphi,f)$ does not satisfy the property $G(2)$. 
\end{theorem}

\begin{proof}
The set $\widetilde{\mathcal{R}}_{\Lambda,\varphi}$ is given in Lemma \ref{Ropen}. Given $f\in \widetilde{\mathcal{R}}_{\Lambda,\varphi}$, by Lemma \ref{Ropen}, there are $k_1,k_2\in \mathbb{Z}$ with $k_1\neq k_2$, such that  $0\in I$, where $I$ is an $(f\circ\varphi^{k_1}-f\circ\varphi^{k_2},W_q,\tilde{d})$-interval for some neighborhood $W_q$ of $q$. By definition, $HD((f\circ\varphi^{k_1}-f\circ\varphi^{k_2})|_{\Lambda}^{-1}(\{0\}))>\tilde{d}$, in particular $(f\circ\varphi^{k_1}-f\circ\varphi^{k_2})|_{\Lambda}^{-1}(\{0\})$ is uncountable, so we can take some $x\in (f\circ\varphi^{k_1}-f\circ\varphi^{k_2})|_{\Lambda}^{-1}(\{0\})\setminus \textit{Per}(\varphi)$. This is what we wanted to prove. 
\end{proof}

\section{Realization theorem}
We now prove Theorem \ref{principal2}.

\begin{proof}

Consider any surface $S$ with a horseshoe $\Lambda$ associated with some conservative diffeomorphism $\varphi:S\rightarrow S$ and a differentiable function $f_0:S\rightarrow\mathbb{R}$ such that $$HD(\mathcal{L}_{\Lambda,\varphi,f_0})=HD(\ell_{\varphi,f_0}(\Lambda))=HD(\Lambda)<1.$$
One way to get this is to consider some conservative diffeomorphism $\varphi$ close to some conservative diffeomorphism $\varphi_0:S\rightarrow S$ with a horseshoe $\Lambda_0\subset S$ with $HD(\Lambda_0)<1$, the continuation $\Lambda=\Lambda(\varphi)$ of $\Lambda_0$ and some function $f_0\in \mathcal{R}_{\varphi,\Lambda}$ where $\mathcal{R}_{\varphi,\Lambda}\subset C^r(S,\mathbb{R})$ is a residual set (see \cite{GCD}). 

As $0<HD(\mathcal{L}_{\Lambda,\varphi,f_0})<1$, we see that $\mathcal{L}_{\Lambda,\varphi,f_0}$ is uncountable and has empty interior. Since $\mathcal{L}_{\Lambda,\varphi,f_0}$ is a compact set, the Cantor--Bendixon theorem ensures that $\mathcal{L}_{\Lambda,\varphi,f_0}=\tilde{K}\cup E$ where $\tilde{K}$ is a non-empty perfect set (compact with empty interior) and $E$ is countable. Note that there exists a continuous and increasing function $f_1:\mathcal{L}_{\Lambda,\varphi,f_0}\rightarrow \tilde{K}$ such that $f_1(\tilde{K})=\tilde{K}$; the function can be defined on $E\cap (a,b)$ where $(a,b)$ is a component interval of $\mathbb{R}\setminus \tilde{K}$, as follows: 
\begin{equation*}
f_1(x)=
    \begin{cases}
        a & \text{if } x<c\\
        b & \text{if } x>d.
    \end{cases}
\end{equation*}
where $(c,d)\subset (a,b)$ and $(c,d)\cap E=\emptyset$. For $x\in (-\infinity,\min \tilde{K})$ define $f_1(x)=\min \tilde{K}$ and for $x\in E\cap (\max \tilde{K},\infinity)$ define $f_1(x)=\max \tilde{K}$. Note that $\tilde{K}$ is a Cantor set and then, as is well known, it is possible to find an increasing and surjective function $f_2:\tilde{K}\rightarrow K$. Define $f=f_3\circ f_0$, where $f_3$ is a continuous and increasing extension of $f_2\circ f_1$ to the whole line $\mathbb{R}$. Note that, since $f_3$ is increasing, for $x\in \Lambda$
$$\ell_{\varphi,f}(x)=\limsup\limits_{n\rightarrow\infinity}f(\varphi^n(x))=f_3(\limsup\limits_{n\rightarrow\infinity}f_0(\varphi^n(x)))=f_2\circ f_1\circ \ell_{\varphi,f_0}(x)$$
and then
$$\mathcal{L}_{\Lambda,\varphi,f}=(f_2\circ f_1)(\mathcal{L}_{\Lambda,\varphi,f_0})=K.$$
This finishes the proof of the theorem.
\end{proof}

\begin{remark}
Note that, in general, a function $f$ like the one given in Theorem \ref{principal2} cannot be differentiable (or even Lipschitz) because in that case $HD(\mathcal{L}_{\Lambda,\varphi,f})\leq HD(\Lambda)<1,$ 
and then if $HD(K)\geq 1$, $\mathcal{L}_{\Lambda,\varphi,f}\neq K$. A question that remains open is whether, given a non-empty compact set $K\subset \mathbb{R}$, it is possible to find a horseshoe $\Lambda$ of some diffeomorphism $\varphi:S\rightarrow S$, and a differentiable function $f:S\rightarrow \mathbb{R}$ such that $\mathcal{L}_{\Lambda,\varphi,f}=K$.

\end{remark}

\end{document}